\documentclass[12pt,final]{amsart}
\usepackage[dvipsnames]{xcolor}
\usepackage{amsmath,amssymb,amsthm,mathtools,mathrsfs}
\usepackage[unicode,colorlinks=true,linkcolor=Red,citecolor=Green,urlcolor=black]{hyperref}
\hypersetup{pdftitle={Complex geometric optics and the local Calder\'on problem},
 pdfsubject={Local boundary measurements for the conductivity and Schr\"odinger equations},
 pdfauthor={Ali Feizmohammadi and Katya Krupchyk}}
\renewcommand{\baselinestretch}{1.10}
\allowdisplaybreaks[1]
\numberwithin{equation}{section}
\newtheorem{theorem}{Theorem}[section]
\newtheorem{proposition}[theorem]{Proposition}
\newtheorem{lemma}[theorem]{Lemma}
\theoremstyle{remark}
\newtheorem*{rem}{Remark}
\def\p{\partial}
\newcommand{\dd}{\,d}
\renewcommand{\leq}{\leqslant}
\renewcommand{\geq}{\geqslant}

\newcommand{\R}{\mathbb R}
\newcommand{\C}{\mathbb C}
\newcommand{\supp}{\operatorname{supp}}
\newcommand{\eps}{\varepsilon}
\newcommand{\TT}{\mathcal T}
\newcommand{\cP}{\mathcal P_L}
\newcommand{\ii}{\mathrm i}
\newcommand{\bd}{\overline{\partial}}
\newcommand{\wh}{\widehat}
\newcommand{\ol}{\overline}
\newcommand{\re}{\operatorname{Re}}
\newcommand{\im}{\operatorname{Im}}
\newcommand{\arxiv}[1]{\href{https://arxiv.org/abs/#1}{\mbox{arXiv:#1}}}

\title[The local Calder\'on problem]{Complex geometric optics and the~local~Calder\'on~problem}
\date{}
\author[Feizmohammadi]{Ali Feizmohammadi}
\address{Department of Mathematics, University of Toronto, Bahen Centre, 40 St. George St., Toronto, Ontario, Canada, M5S 2E4}
\email{ali.feizmohammadi@utoronto.ca}

\author[Krupchyk]{Katya Krupchyk}
\address{Department of Mathematics, University of California, Irvine, CA 92697-3875, USA}
\email{katya.krupchyk@uci.edu}

\begin{document}

\begin{abstract}
We give an alternative proof of global uniqueness in the local
Calder\'on problem for smooth isotropic conductivities in
dimensions three and higher. Our proof combines complex
geometric optics solutions with linear phases and a
Phragm\'en--Lindel\"of principle for a nonlocal
$\bar\partial$-inequality in the complex frequency variables.
\end{abstract}

\maketitle
\flushbottom
\lefthyphenmin=3\righthyphenmin=3

\section{Introduction}

Let $\Omega\subset\R^n$, $n\geq3$, be a bounded connected open set
with smooth boundary.  Let $\gamma\in C^\infty(\ol\Omega)$ be a
real-valued function representing the electrical conductivity
of $\Omega$, and assume that $\gamma>0$ on $\ol\Omega$.
For any $g\in C^\infty(\p\Omega)$, the Dirichlet problem
\[
 \begin{cases}
 \operatorname{div}(\gamma\nabla u)=0 &\text{in }\Omega,\\
 u=g &\text{on }\p\Omega
 \end{cases}
\]
has a unique solution $u\in C^\infty(\ol\Omega)$, representing
the electric potential in $\Omega$ when the voltage $g$ is
applied on $\p\Omega$. For a nonempty open set $\Gamma\subseteq\p\Omega$,
we define the local Dirichlet-to-Neumann (DN) map by
\[
 \Lambda_\gamma^\Gamma:C_c^\infty(\Gamma)\to C^\infty(\Gamma),
 \qquad g\mapsto(\gamma\p_\nu u)|_\Gamma,
\]
where $\nu$ is the unit outer normal to $\p\Omega$. 

In his seminal paper \cite{Cal}, Calder\'on asked whether
the full DN map $\Lambda_\gamma^{\p\Omega}$ determines
$\gamma$ in $\Omega$. In dimensions $n\geq3$, global
uniqueness in the full data problem for smooth
conductivities was established in the celebrated work
\cite{SU} by means of complex
geometric optics (CGO) solutions with linear phases.

In the local Calder\'on problem one asks whether the
local DN map $\Lambda_\gamma^\Gamma$ still determines
$\gamma$ in $\Omega$ for an arbitrary nonempty open set
$\Gamma\subset\p\Omega$. The following major result was obtained in
\cite[Corollary~1.3]{OAI} as a consequence of the solution
of the local anisotropic Calder\'on problem for smooth
metrics.

\begin{theorem}\label{thm_cond}
Let $\gamma_1,\gamma_2\in C^\infty(\ol\Omega)$ be such that
$\gamma_1,\gamma_2>0$ on $\ol\Omega$. If
$\Lambda_{\gamma_1}^\Gamma=\Lambda_{\gamma_2}^\Gamma$, then
$\gamma_1=\gamma_2$ in $\Omega$.
\end{theorem}

The purpose of this paper is to give a different proof of
Theorem~\ref{thm_cond}, entirely independent of the arguments
in \cite{OAI,OAIconn}.

As in \cite{SU,BU,KSU}, we shall deduce Theorem~\ref{thm_cond}
from the corresponding result for the Schr\"odinger equation.
For $q\in C^\infty(\ol\Omega;\C)$, consider the Dirichlet
problem
\begin{equation}\label{Sch}
 \begin{cases}
 (-\Delta+q)u=0 &\text{in }\Omega,\\
 u=g &\text{on }\p\Omega.
 \end{cases}
\end{equation}
We shall make the following assumption on $q$.
\begin{equation*}\tag{H}\label{H}
 \text{Zero is not a Dirichlet eigenvalue of }-\Delta+q
 \text{ in }\Omega.
\end{equation*}
Under \eqref{H}, for any $g\in C^\infty(\p\Omega)$, the
problem \eqref{Sch} has a unique solution
$u\in C^\infty(\ol\Omega)$. We define the local DN map by
\[
 N_q^\Gamma:C_c^\infty(\Gamma)\to C^\infty(\Gamma),
 \qquad g\mapsto\p_\nu u|_\Gamma.
\]

The following result is a special case of
\cite[Corollary~1.6]{CFKU}.

\begin{theorem}\label{thm_main}
Let $q_1,q_2\in C^\infty(\ol\Omega;\C)$ satisfy \eqref{H}.
If $N_{q_1}^\Gamma=N_{q_2}^\Gamma$, then $q_1=q_2$ in $\Omega$.
\end{theorem}

The reduction of Theorem~\ref{thm_cond} to
Theorem~\ref{thm_main} is standard and relies on boundary
determination, the Liouville transformation and unique
continuation from the boundary, see \cite{KV,SUrem,AG,FSU}.  Notice that the
same reduction, together with \cite[Corollary~1.6]{CFKU},
gives the conclusion of Theorem~\ref{thm_cond} for
conductivities in $C^{1,1}(\ol\Omega)$, with the local
DN maps understood in the weak sense. Indeed, in this case
$\gamma^{-1/2}\Delta\gamma^{1/2}\in L^\infty(\Omega)$.

A standard application of Green's formula reduces
Theorem~\ref{thm_main} to the special case $f=q_2-q_1$
of the following density result.

\begin{theorem}\label{thm_density}
Let $q_1,q_2\in C^\infty(\ol\Omega;\C)$ satisfy \eqref{H}.
Suppose that $f\in L^1(\Omega;\C)$ satisfies
\begin{equation}\label{identity}
 \int_\Omega f u_1u_2\dd x=0
\end{equation}
for all $u_j\in C^\infty(\ol\Omega)$ satisfying
\[
 (-\Delta+q_j)u_j=0\quad\text{in }\Omega,\qquad
 u_j|_{\p\Omega}\in C_c^\infty(\Gamma),\quad j=1,2.
\]
Then $f=0$ almost everywhere in $\Omega$.
\end{theorem}

By duality, the linear span of the products $u_1u_2$ in
Theorem~\ref{thm_density} is dense in $L^p(\Omega)$ for every
$1\leq p<\infty$.

For $f\in L^2(\Omega)$, Theorem~\ref{thm_density} is a
special case of \cite[Theorem~1.5]{CFKU}, where the
potentials are allowed to belong to $L^\infty(\Omega;\C)$.
The proof in \cite{CFKU} uses a continuation argument for
mixed Green kernels adapted from \cite{OAI,OAIconn}.

Our proof of Theorem~\ref{thm_density} is based on the
CGO solutions with linear phases constructed in \cite{SU} to solve the full data problem.
It is perhaps surprising that linear phases suffice even
when both the Dirichlet data and the Neumann measurements
are confined to the same arbitrarily small open set $\Gamma$.
The $\bd$-equation satisfied by the CGO solutions gives
rise to a nonlocal $\bd$-inequality in the complex frequency
variables. The main step in our proof is to establish a
Phragm\'en--Lindel\"of principle for this inequality,
which allows us to propagate exponential smallness.

\begin{rem}
Assumption~\eqref{H} is made for simplicity of presentation
and is used to ensure the unique solvability of the Dirichlet
problems in Sections~\ref{sec_boundary} and~\ref{sec_global}.
It can be removed in Theorems~\ref{thm_main} and
\ref{thm_density}, provided that in the former the local
DN maps are replaced by the local Cauchy data sets,
cf.\ \cite[Sections~7.3, 9.1 and~9.3]{CFKU}.
\end{rem}

\begin{rem}
In Theorems~\ref{thm_cond}--\ref{thm_density}, we have
restricted ourselves to smooth conductivities and potentials
for simplicity of presentation. We expect that our approach
can be extended to bounded potentials and to certain classes
of unbounded potentials. We shall not pursue these extensions
here.
\end{rem}

\subsection{Previous literature}

Let us first recall some global uniqueness results for the
local Calder\'on problem in dimensions three and higher.
In \cite{AU}, global uniqueness for the Schr\"odinger
equation was established for an arbitrary nonempty open
set $\Gamma$, under the assumption that the potential is
known in a neighborhood of $\p\Omega$. In \cite{Isakov},
global uniqueness was obtained in certain geometries where
the inaccessible part of the boundary is flat or spherical.
In both works the full data argument of \cite{SU} was
adapted to the local problem by means of Runge
approximation in \cite{AU} and reflection in \cite{Isakov}.

The first global uniqueness result for the Calder\'on
problem with partial data in the class of bounded potentials, without any a priori knowledge
of the potential near the boundary or special geometric
assumptions on the domain, was obtained in the fundamental
work \cite{BU}. Specifically, it was shown that Neumann measurements on
a suitable portion of the boundary (slightly more than
a hemisphere in the case of a ball) suffice to determine
the potential uniquely, provided that the Dirichlet data
are allowed to vary on all of $\p\Omega$. In the breakthrough paper \cite{KSU}, it was shown that
the Neumann measurements can be confined to a possibly
very small open subset of the boundary, depending on the
geometry of $\Omega$, and that the support of the Dirichlet
data can also be restricted to a suitable neighborhood
of the complement of this set in $\p\Omega$.

The proofs of both results rely on Carleman estimates
with boundary terms. While linear weights were used in
\cite{BU}, a much broader class of weights, the so-called
limiting Carleman weights, was introduced in \cite{KSU},
with logarithmic weights playing a crucial role in the
proof. The approaches of \cite{KSU} and \cite{Isakov}
were subsequently combined and extended in \cite{KSm}.
For a survey of the Calder\'on problem with partial data,
see \cite{KS}.

In dimension two, the local Calder\'on problem was solved
in \cite{IUY} for an arbitrary nonempty open set $\Gamma$
by constructing CGO solutions with holomorphic phases
which are real on $\p\Omega\setminus\Gamma$. See also
the very recent preprint \cite{Har}.

Let us finally mention some results concerning the linearized
local Calder\'on problem. Notice that when $q_1=q_2=q$,
Theorem~\ref{thm_density} implies the injectivity of the
linearization of the local DN map for the Schr\"odinger
equation at $q$. When $q=0$, Theorem~\ref{thm_density}
was proved in \cite{DKSU} for $f\in L^\infty(\Omega)$.
For the case $f\in L^1(\Omega)$, see \cite[Section~4]{CGU}
and \cite[Theorem~1.3]{ST}. For important results in an
analytic background, see \cite{SjU,BLU}.

\subsection{Outline of the proof}\label{sec_outline}

Following \cite{DKSU}, we first show that the integral identity
\eqref{identity} implies that $f$ vanishes near each $p\in\Gamma$.
The global result then follows by a Runge approximation argument.
Fix $p\in\Gamma$. By a Kelvin transformation and a rigid motion
we may assume that
\begin{equation}\label{halfspace}
 p=0,\qquad x_1<0\quad\text{on }\ol\Omega\setminus\{0\}.
\end{equation}

As in \cite{SU}, we use CGO solutions with linear phases of
the equations $(-\Delta+q_j)\psi_j=0$ in $\Omega$, $j=1,2$.
For $\zeta\in\C^n$ with $\zeta^2=\zeta\cdot\zeta=0$ and
$|\re\zeta|$ sufficiently large, these solutions are of the form
\begin{equation}\label{cgo}
 \psi_j(x,\zeta)=e^{x\cdot\zeta}\mu_j(x,\zeta),\qquad
 \|\mu_j(\cdot,\zeta)-1\|_{C(\ol\Omega)}=O(|\zeta|^{-1}).
\end{equation}
In view of \eqref{halfspace}, we would like the product of
the two exponential factors to have modulus $e^{Ax_1}$,
where $A\geq1$. We therefore consider pairs of such
frequencies with $\re(\zeta+\eta)=Ae_1$, where
$e_1=(1,0,\ldots,0)$, and set
\[
 \TT(\zeta,\eta)=\int_\Omega f(x)\psi_1(x,\zeta)
                 \psi_2(x,\eta)\dd x,\qquad
 t=\frac{|\re(\zeta-\eta)|}{A}.
\]

If the boundary traces of the two CGO solutions were compactly
supported in $\Gamma$, the integral identity \eqref{identity}
would give $\TT(\zeta,\eta)=0$. In general, we have to correct
their boundary values. When $t$ is small, both $\re\zeta/A$
and $\re\eta/A$ are close to $e_1/2$. By \eqref{halfspace},
the exponential decay of each solution near
$\p\Omega\setminus\Gamma$ dominates the possible growth of
the other in $\ol\Omega$. Estimating the error introduced by
the boundary corrections, we obtain, for some $C,c_0,d>0$,
\[
 |\TT(\zeta,\eta)|\leq Ce^{-c_0A},\qquad t\leq2d.
\]

On the other hand, to remove the amplitudes $\mu_1$ and
$\mu_2$, we would like to let $|\zeta|,|\eta|\to\infty$
while keeping $\zeta+\eta=Ae_1-\ii\xi$ fixed. Since $n\geq3$,
this is possible for each $A\geq1$ and $\xi\in\R^n$, see
\eqref{phases}. Extending $f$ by zero outside $\Omega$ and using \eqref{cgo},
we then obtain
\[
 \TT(\zeta,\eta)\longrightarrow
 \int_\Omega e^{Ax_1-\ii x\cdot\xi}f(x)\dd x
 =\wh{e^{Ax_1}f}(\xi).
\]
However, in this limit $t\to\infty$, and the preceding
exponential estimate no longer applies.

The main step in our proof is therefore to propagate the
exponential smallness of $\TT$ from $d\leq t\leq2d$ to
$t\geq2$, uniformly in the frequencies.  To this end, we make use of the $\bd$-equation satisfied
by the CGO solutions in the complex frequency variables,
see \eqref{dbar} in Appendix~\ref{sec_dbar}.

In the planar Calder\'on problem with full data and $L^p$
potentials, $p>1$, a system of $\bd$-equations was used in
\cite[Propositions~3.2 and~4.4]{Fei} to pass from estimates
on a fixed annulus in the complex frequency plane to estimates
at infinity.

Here we prove a Phragm\'en--Lindel\"of principle for a nonlocal
$\bd$-inequality, see Proposition~\ref{prop_annular}. The idea
is to bound $e^F|\TT|$ for $t\geq d$ with a suitable weight
$F$ by considering holomorphic discs
$z\mapsto(\zeta(z),\eta(z))$ in the space of admissible pairs
of frequencies. Notice that it is only in passing to the limit
above that we need to keep $\zeta+\eta$ fixed. In the
propagation argument we shall allow both $A$ and $t$ to vary
along the discs.

If $\TT$ were holomorphic along such a disc, $\log|\TT|$
would be harmonic wherever $\TT\ne0$. Thus $e^F|\TT|$
could not attain a positive maximum at the center of the disc
if the weight $F$ were strictly subharmonic there.
The natural choice $F=\lambda A$, $\lambda>0$, does not
have this property, since $A$ is harmonic along every
holomorphic disc.

In general, the $\bd$-equations for the CGO solutions couple
$\TT(\zeta,\eta)$ to its values at other pairs of frequencies
with the same real parts. Taking $F$ to depend only on
$\re\zeta$ and $\re\eta$, we can therefore estimate
$e^F|\p_{\bar z}\TT|$ along the disc in terms of the supremum
of $e^F|\TT|$. The main point is to choose the weight and
the disc centered at a maximizing pair so that the quantitative
maximum principle of Lemma~\ref{lem_max} rules out large maxima.
The freedom to vary $A$ will be crucial in the choice of the
tangent vector to the disc.

Having established the exponential estimate for $t\geq2$,
we pass to the limit above to obtain, for some $C,c>0$,
\begin{equation}\label{Fourier}
 \big|\wh{e^{Ax_1}f}(\xi)\big|\leq Ce^{-cA},
 \qquad A\geq1,\quad \xi\in\R^n.
\end{equation}
By Fourier inversion, this implies that $f=0$ almost everywhere
in $\{x_1>-c\}$, see Section~\ref{sec_local}.

\subsection{Organization of the paper}
In Section~\ref{sec_main} we prove Theorem~\ref{thm_density}.
In Subsection~\ref{sec_free} we give a short alternative proof
of Proposition~\ref{prop_local} when $q_1=q_2=0$, based on
the classical Phragm\'en--Lindel\"of principle in one complex
variable. The proof in the general case makes use of two
results, a Phragm\'en--Lindel\"of principle for a nonlocal
$\bd$-inequality and a $\bd$-estimate for CGO solutions.
We prove the former in Section~\ref{sec_annular}.
For completeness and for the convenience of the reader,
we give a proof of the latter in Appendix~\ref{sec_dbar}.

\section{Proof of Theorem~\ref{thm_density}}\label{sec_main}

\subsection{Local determination}\label{sec_reduction_local}
As in \cite{DKSU}, the main step in the proof of
Theorem~\ref{thm_density} is to establish the following
local result.

\begin{proposition}\label{prop_local}
Let $q_1,q_2\in C^\infty(\ol\Omega;\C)$ satisfy \eqref{H} and suppose that
$f\in L^1(\Omega)$ satisfies \eqref{identity} for all pairs of
solutions as in Theorem~\ref{thm_density}. Then for each $p\in\Gamma$
there exists $r>0$ such that
\[
 f=0\quad\text{in }\Omega\cap B(p,r).
\]
\end{proposition}

We shall deduce Theorem~\ref{thm_density} from
Proposition~\ref{prop_local} in Section~\ref{sec_global}
by a Runge approximation argument.

Let us now turn to the proof of Proposition~\ref{prop_local}.
We begin with a standard geometric reduction based on the
Kelvin transformation, as in \cite[Section~3]{DKSU}.
Fix $p\in\Gamma$. We shall arrange that the tangent
hyperplane to $\p\Omega$ at $p$ meets $\ol\Omega$ only
at $p$. To this end, since $\p\Omega$ is smooth, we may choose
an exterior ball of radius $R>0$ whose closure meets
$\ol\Omega$ precisely at $p$. After translating the center
of this ball to the origin, we have
\[
 |p|=R,\qquad |x|>R\quad\text{on }\ol\Omega\setminus\{p\}.
\] 
Let $\Phi(x)=x/|x|^2$. Then $\Phi(\ol\Omega)$ is contained
in $\ol{B(0,1/R)}$ and meets its boundary only at $\Phi(p)$. Recall the identity for the Kelvin transform
\[
 \Delta\big(|x|^{2-n}u(\Phi(x))\big)
 =|x|^{-n-2}(\Delta u)(\Phi(x)).
\]
Thus, setting
\[
 \widetilde u(x)=|x|^{2-n}u(\Phi(x)),\qquad
 \widetilde q(x)=|x|^{-4}q(\Phi(x)),
\]
we have
\[
 (-\Delta+\widetilde q)\widetilde u(x)
 =|x|^{-n-2}\big((-\Delta+q)u\big)(\Phi(x)),
 \qquad x\in\Phi(\Omega),
\]
see \cite[Chapter~6]{FSU}. Furthermore, since
$|\det D\Phi(x)|=|x|^{-2n}$, a change of variables gives
\[
 \int_\Omega f u_1u_2\dd x
 =\int_{\Phi(\Omega)}
 \widetilde f\widetilde u_1\widetilde u_2\dd x,
 \qquad \widetilde f(x)=|x|^{-4}f(\Phi(x)).
\]
Since $\ol\Omega$ is bounded and separated from the origin,
the transformed potentials $\widetilde q_j$ and solutions
$\widetilde u_j$, $j=1,2$, are smooth up to the boundary
and $\widetilde f\in L^1(\Phi(\Omega))$. The Kelvin
transformation is its own inverse and takes traces compactly
supported in $\Gamma$ to traces compactly supported in
$\Phi(\Gamma)$. Thus \eqref{identity} holds in the
transformed domain for all pairs of solutions whose
boundary traces are compactly supported in $\Phi(\Gamma)$.
Since the Kelvin transformation also preserves the zero Dirichlet
boundary condition, \eqref{H} holds for the transformed potentials.

After applying a rigid motion and reverting to our original
notation, we may and will therefore assume that
\begin{equation}\label{halfspace_local}
 p=0,\qquad x_1<0\quad\text{on }\ol\Omega\setminus\{0\}.
\end{equation}
Extending $f$ by zero outside $\Omega$, we shall establish
\eqref{Fourier}, namely,
\[
 \big|\wh{e^{Ax_1}f}(\xi)\big|
 =\left|\int_\Omega e^{Ax_1-\ii x\cdot\xi}f(x)\dd x\right|
 \leq Ce^{-cA},\qquad A\geq1,\quad \xi\in\R^n,
\]
for some $C,c>0$ independent of $A$ and $\xi$.
As we shall see in Section~\ref{sec_local}, this estimate
implies that $f=0$ almost everywhere in $\{x_1>-c\}$
and hence in a neighborhood of the origin.

\subsection{A consequence of the integral identity}\label{sec_boundary}
To prove \eqref{Fourier}, we would like to substitute the CGO
solutions with linear phases constructed in \cite{SU} into
the integral identity \eqref{identity}. However, their boundary
traces need not be compactly supported in $\Gamma$. Let us
estimate the error introduced by cutting off their boundary
values.

For the moment, let $w_j\in C^\infty(\ol\Omega)$ be arbitrary
solutions of $(-\Delta+q_j)w_j=0$ in $\Omega$, $j=1,2$.
Fix a small open neighborhood $\Gamma_0\Subset\Gamma$ of $0$
in $\p\Omega$ and let $\rho\in C_c^\infty(\Gamma)$ be such that
$0\leq\rho\leq1$ and $\rho=1$ near $\ol{\Gamma_0}$.
By \eqref{H}, the Dirichlet problems
\[
 \begin{cases}
 (-\Delta+q_j)u_j=0 &\text{in }\Omega,\\
 u_j=\rho w_j &\text{on }\p\Omega,
 \end{cases}
 \qquad j=1,2,
\]
have unique solutions $u_j$, which belong to $C^\infty(\ol\Omega)$
by elliptic regularity up to the boundary, see
\cite[Theorem~8.13]{GT}.
Since $u_j|_{\p\Omega}\in C_c^\infty(\Gamma)$, it follows
from \eqref{identity} that
\[
 \int_\Omega f w_1w_2\dd x
 =\int_\Omega f\big((w_1-u_1)w_2+u_1(w_2-u_2)\big)\dd x.
\]
Consequently,
\begin{equation}\label{boundary_est_prelim}
 \begin{aligned}
 \left|\int_\Omega f w_1w_2\dd x\right|
 \leq \|f\|_{L^1(\Omega)}\big(&
 \|w_1-u_1\|_{C(\ol\Omega)}\|w_2\|_{C(\ol\Omega)}\\
 &+\|u_1\|_{C(\ol\Omega)}\|w_2-u_2\|_{C(\ol\Omega)}\big).
 \end{aligned}
\end{equation}

To control the differences $w_j-u_j$ in \eqref{boundary_est_prelim},
we shall use the following estimate for the Dirichlet problem. For $q=q_j$ and $P_q=-\Delta+q$,
we have
\begin{equation}\label{inverse}
 \|v\|_{C(\ol\Omega)}
 \leq C\big(\|P_qv\|_{L^n(\Omega)}+\|v\|_{C(\p\Omega)}\big),
 \qquad v\in C^\infty(\ol\Omega).
\end{equation}
Here we shall only need \eqref{inverse} when $P_qv=0$,
while the full estimate will be used in Section~\ref{sec_global}.

To prove \eqref{inverse}, let $h\in C^\infty(\ol\Omega)$ be the
harmonic extension of $v|_{\p\Omega}$, see \cite[Theorem~8.14]{GT}.
Recall that $W^{2,r}(\Omega)\hookrightarrow C(\ol\Omega)$
for $r>n/2$, see \cite[Theorem~7.26]{GT}.
Since $v-h$ vanishes on $\p\Omega$ and $P_q(v-h)=P_qv-qh$,
we obtain
\[
 \|v-h\|_{C(\ol\Omega)}
 \leq C\|v-h\|_{W^{2,n}(\Omega)}
 \leq C\|P_qv-qh\|_{L^n(\Omega)}.
\]
For the second inequality we apply \cite[Theorem~9.13]{GT}
to the Laplacian and use that $q$ is bounded. In view of
\eqref{H}, the term $\|v-h\|_{L^n(\Omega)}$ can be removed
by a compactness argument, see the proof of
\cite[Lemma~9.17]{GT}. Since $\Delta|h|^2=2|\nabla h|^2\geq0$,
the maximum principle \cite[Theorem~2.3]{GT} gives
$\|h\|_{C(\ol\Omega)}\leq\|v\|_{C(\p\Omega)}$,
and \eqref{inverse} follows.

As $w_j$ and $u_j$ solve the same equation, applying
\eqref{inverse} to their difference gives
\[
 \|w_j-u_j\|_{C(\ol\Omega)}
 \leq C\|(1-\rho)w_j\|_{C(\p\Omega)}
 \leq C\|w_j\|_{C(\p\Omega\setminus\Gamma_0)}.
\]
In particular, by the triangle inequality,
$\|u_j\|_{C(\ol\Omega)}\leq C\|w_j\|_{C(\ol\Omega)}$.
Inserting these estimates into \eqref{boundary_est_prelim},
we obtain
\begin{equation}\label{boundary_est}
 \begin{aligned}
 \left|\int_\Omega f w_1w_2\dd x\right|
 \leq C\|f\|_{L^1(\Omega)}\big(&
 \|w_1\|_{C(\p\Omega\setminus\Gamma_0)}\|w_2\|_{C(\ol\Omega)}\\
 &+\|w_1\|_{C(\ol\Omega)}\|w_2\|_{C(\p\Omega\setminus\Gamma_0)}\big).
 \end{aligned}
\end{equation}
Here $C>0$ is independent of $f,w_1,w_2$.

We shall apply \eqref{boundary_est} with $w_1$ and $w_2$
taken to be CGO solutions with linear phases.
By \eqref{halfspace}, $x_1$ is bounded away from zero on
$\p\Omega\setminus\Gamma_0$. We shall use this fact to choose
the complex frequencies of $w_1$ and $w_2$ so that the
exponential decay of each solution on
$\p\Omega\setminus\Gamma_0$ dominates the possible growth
of the other in $\ol\Omega$. This will allow us to obtain
an exponentially small bound in $A$ for the integral on
the left hand side of \eqref{boundary_est}.

\subsection{The case of vanishing potentials}\label{sec_free}

Before turning to the general case, let us give a short
alternative proof of Proposition~\ref{prop_local} when
$q_1=q_2=0$. This will also allow us to explain the main
difficulty arising in the presence of the potentials.

The proof of the local result in \cite{DKSU} uses the
Segal--Bargmann transform and is inspired by the proof of
Kashiwara's Watermelon theorem. Our starting point is an
exponential estimate similar to the one obtained in
\cite[Section~3]{DKSU}. We observe that, keeping the Fourier
frequency fixed, we may deduce the local vanishing of $f$
directly from the classical Phragm\'en--Lindel\"of principle
in one complex variable, cf.\ also \cite[Section~2]{SjU} and the
proof of \cite[Lemma~3.15]{FKU}.

Let $e_1=(1,0,\ldots,0)$ be the first standard basis vector
of $\R^n$. Since $0\in\Gamma_0$, it follows from
\eqref{halfspace_local} that $x_1<0$ on the compact set
$\p\Omega\setminus\Gamma_0$. We may therefore fix $c_0>0$
such that
\begin{equation}\label{c0}
 x_1\leq-4c_0\quad\text{on }\p\Omega\setminus\Gamma_0.
\end{equation}

Fix $A\geq1$ and $\xi\in\R^n$. To estimate
$\wh{e^{Ax_1}f}(\xi)$, we shall use harmonic exponentials
whose product is $e^{Ax_1-\ii x\cdot\xi}$.
Keeping $e_1$ fixed, choose a unit vector $e_2\perp e_1$
such that $\xi\in\operatorname{span}\{e_1,e_2\}$.
Thus we may write $\xi=\xi_1e_1+\xi_2e_2$.
Since $n\geq3$, we may choose a unit vector $e_3$
orthogonal to both $e_1$ and $e_2$.

Let $Z=Ae_1-\ii\xi$ and choose $\delta\in\C$ such that $\delta^2=-Z^2$.
Setting
\begin{equation}\label{free_freq}
 \zeta_0=\tfrac12(Z+\delta e_3),\qquad
 \eta_0=\tfrac12(Z-\delta e_3),
\end{equation}
we have $\zeta_0^2=\eta_0^2=0$ and $\zeta_0+\eta_0=Z$.
Notice that
\[
 2(\re\delta)^2
 =|\delta|^2+\re(\delta^2)
 =|Z^2|-\re(Z^2)
 \leq |Z|^2-\re(Z^2)=2|\xi|^2.
\]
It follows that
\begin{equation}\label{free_distance}
 \left|\re\zeta_0-\tfrac A2e_1\right|
 =\left|\re\eta_0-\tfrac A2e_1\right|
 =\tfrac12|\re\delta|\leq\tfrac12|\xi|.
\end{equation}

Consider the harmonic functions
\[
 w_1(x)=e^{x\cdot\zeta_0},\qquad
 w_2(x)=e^{x\cdot\eta_0}.
\]
By \eqref{free_distance} and the Cauchy--Schwarz inequality,
we have
\[
 \max\{x\cdot\re\zeta_0,x\cdot\re\eta_0\}
 \leq\tfrac12(Ax_1+|\xi||x|),\qquad x\in\ol\Omega.
\]
Since $\Omega$ is bounded, it follows from
\eqref{halfspace_local} and \eqref{c0} that
\[
 \|w_j\|_{C(\ol\Omega)}\leq C_\xi,\qquad
 \|w_j\|_{C(\p\Omega\setminus\Gamma_0)}
 \leq C_\xi e^{-2c_0A},\qquad j=1,2.
\]
As $w_1w_2=e^{Ax_1-\ii x\cdot\xi}$, an application of
\eqref{boundary_est} gives
\begin{equation}\label{free_est}
 \left|\wh{e^{Ax_1}f}(\xi)\right|
 =\left|\int_\Omega e^{Ax_1-\ii x\cdot\xi}f(x)\dd x\right|
 \leq C_\xi e^{-2c_0A},\qquad A\geq1.
\end{equation}
Here and in what follows $C_\xi>0$ may depend on $\xi$
but is independent of $A$.

Notice that, compared with \eqref{Fourier}, the constant
$C_\xi$ in \eqref{free_est} may depend on $\xi$. Let us
show that \eqref{free_est} nevertheless suffices to conclude
that $f=0$ almost everywhere in $\{x_1>-2c_0\}$.

Keeping $\xi\in\R^n$ fixed, consider the entire function
\[
 F(z)=\int_{\{x_1>-2c_0\}}
 e^{z(x_1+2c_0)-\ii x\cdot\xi}f(x)\dd x,\qquad z\in\C.
\]
Since $f$ is supported in $\{x_1\leq0\}$, we have
\[
 |F(z)|\leq\|f\|_{L^1(\Omega)}
 e^{2c_0\max\{\re z,0\}},\qquad z\in\C.
\]
In particular, $F$ is of exponential type and bounded in
the half-plane $\re z\leq0$. Furthermore, by
\eqref{free_est}, for $A\geq1$, we have
\[
 \begin{aligned}
 |F(A)|
 &\leq e^{2c_0A}
 \left|\int_\Omega e^{Ax_1-\ii x\cdot\xi}f(x)\dd x\right|
 +\int_{\{x_1\leq-2c_0\}}
 e^{A(x_1+2c_0)}|f(x)|\dd x\\
 &\leq C_\xi+\|f\|_{L^1(\Omega)}.
 \end{aligned}
\]
Thus, by continuity, $F$ is bounded on the positive real
axis. Since $F$ is also bounded on the imaginary axis and
is of exponential type, an application of the classical
Phragm\'en--Lindel\"of principle in each of the two quadrants
of the right half-plane shows that $F$ is bounded in $\C$.
By Liouville's theorem, $F$ is constant. Since $F(-A)\to0$ as $A\to\infty$ by dominated convergence,
we have $F\equiv0$.

In particular,
\[
 0=F(0)=\int_{\{x_1>-2c_0\}}e^{-\ii x\cdot\xi}f(x)\dd x.
\]
Since $\xi\in\R^n$ is arbitrary, the injectivity of the
Fourier transform gives $f=0$ almost everywhere in
$\{x_1>-2c_0\}$. Undoing the rigid motion and the Kelvin
transformation, we obtain Proposition~\ref{prop_local}
when $q_1=q_2=0$.

When the potentials do not vanish, applying \eqref{boundary_est}
to the CGO solutions \eqref{cgo} at the same frequencies
$\zeta_0$ and $\eta_0$ gives, for $A$ sufficiently large,
\begin{equation}\label{eq_diffic_disc}
 \left|\int_\Omega e^{Ax_1-\ii x\cdot\xi}f(x)
       \mu_1(x,\zeta_0)\mu_2(x,\eta_0)\dd x\right|
 \leq C_\xi e^{-2c_0A}.
\end{equation}
However, by \eqref{cgo}, we only know that
$\mu_1\mu_2=1+O(1/A)$, which is insufficient to deduce
\eqref{free_est}.

To remove the amplitudes, we shall let $|\zeta|,|\eta|\to\infty$
while keeping $\zeta+\eta=Ae_1-\ii\xi$ fixed, see
\eqref{phases}. In this limit the amplitudes tend to one,
but the individual CGO solutions may grow exponentially,
and the boundary corrections used in deriving
\eqref{boundary_est} need no longer be exponentially small
in $A$. To overcome this difficulty, we shall propagate
the exponential smallness given by the uniform estimate
\eqref{small_t} below to pairs of arbitrarily large
frequencies with the prescribed sum $\zeta+\eta=Ae_1-\ii\xi$.
The CGO amplitudes, however, need not depend holomorphically
on the complex frequencies. We shall make use of the
$\bd$-estimate of Proposition~\ref{prop_cgo} and a
Phragm\'en--Lindel\"of principle for the resulting nonlocal
$\bd$-inequality, see Proposition~\ref{prop_annular}.

\subsection{Complex geometric optics solutions and the
\texorpdfstring{$\bd$-inequality}{d-bar inequality}}\label{sec_cgo}
Let us collect the properties of the CGO solutions \eqref{cgo}
that we shall need. For the construction of these solutions,
see \cite{Fad,SU}, and for the $\bd$-equation they satisfy
in the complex frequency variable, see \cite{BC, Nachman, HN}.
Since we are interested in integrals of products of two
solutions, see \eqref{boundary_est}, it will be convenient
to state the $\bd$-estimate for a single solution integrated
against an arbitrary $L^1$ function $g$.
In the application, $g$ will be the product of $f$ and the
other solution. We use the convention
\[
 \p_z=\tfrac12(\p_{z_1}-\ii\p_{z_2}),\qquad
 \p_{\bar z}=\tfrac12(\p_{z_1}+\ii\p_{z_2}),\qquad
 z=z_1+\ii z_2.
\]

\begin{proposition}\label{prop_cgo}
Let $q\in C^\infty(\ol\Omega;\C)$. There exist $L\geq1$ and
solutions $\psi(\cdot,\zeta)\in C^\infty(\ol\Omega)$ of
$(-\Delta+q)\psi=0$ in $\Omega$, defined for $\zeta\in\C^n$ with
$\zeta^2=0$ and $|\re\zeta|\geq L$, having the following properties.

\noindent\textup{(i)} We have
\begin{equation}\label{cgo_est}
 \psi(x,\zeta)=e^{x\cdot\zeta}\mu(x,\zeta),\qquad
 \|\mu(\cdot,\zeta)-1\|_{C(\ol\Omega)}\leq\frac{C}{|\zeta|}.
\end{equation}

\noindent\textup{(ii)} The map $\zeta\mapsto\psi(\cdot,\zeta)$
is continuous with values in $C(\ol\Omega)$. Let $r>0$ and
let $z\mapsto\zeta(z)\in\C^n$ be a holomorphic map in
$|z|<r$ such that
\[
 \zeta(z)^2=0,\qquad |\re\zeta(z)|\geq L,\qquad |z|<r.
\]
Then $z\mapsto\psi(\cdot,\zeta(z))$ is of class $C^1$
in $|z|<r$ with values in $C(\ol\Omega)$. For each
$|z|<r$, writing $\zeta=\zeta(z)$, we have
\begin{equation}\label{cgo_dbar_est}
 \left|\int_\Omega g(x)\p_{\bar z}\psi(x,\zeta(z))\dd x\right|
 \leq C\frac{|\zeta'(z)|}{|\zeta|^2}
 \max_{\substack{\widetilde\zeta\in\C^n,\ \widetilde\zeta^2=0\\
                 \re\widetilde\zeta=\re\zeta}}
 \left|\int_\Omega g(x)\psi(x,\widetilde\zeta)\dd x\right|
\end{equation}
for all $g\in L^1(\Omega)$, where $C>0$ is independent
of $g$, $r$, the holomorphic map and $z$.
\end{proposition}

We give the proof of Proposition~\ref{prop_cgo} in
Appendix~\ref{sec_dbar}. Let us point out that \eqref{cgo_dbar_est} is a consequence
of the $\bd$-equation \eqref{dbar}, which expresses
$\p_{\bar z}\psi(\cdot,\zeta(z))$ as a superposition of CGO
solutions at frequencies of the form
\[
 \widetilde\zeta=\zeta+\ii\xi,\qquad
 \xi\in\R^n,\qquad (\zeta+\ii\xi)^2=0,
\]
where $\zeta=\zeta(z)$. In particular, the real part of
the frequency is preserved.

Notice that for $\re\widetilde\zeta=\re\zeta$, the null
condition $\widetilde\zeta^2=0$ is equivalent to
\[
 \im\widetilde\zeta\in(\re\zeta)^\perp,\qquad
 |\im\widetilde\zeta|=|\re\zeta|.
\]
Thus $\im\widetilde\zeta$ ranges over an $(n-2)$-dimensional
sphere. By compactness and the continuity in \textup{(ii)},
the maximum in \eqref{cgo_dbar_est} is attained.

\subsection{Propagation of exponential smallness}\label{sec_PL}
Let $\psi_1$ and $\psi_2$ be the CGO solutions given by
Proposition~\ref{prop_cgo} for $q_1$ and $q_2$, respectively.
We take $L\geq1$ sufficiently large for this proposition to
hold for both potentials and set
\begin{equation}
\label{def_T_identity}
 \TT(\zeta,\eta)=\int_\Omega f(x)\psi_1(x,\zeta)
                              \psi_2(x,\eta)\dd x.
\end{equation}
Let $e_1=(1,0,\ldots,0)$ be the first standard basis vector
of $\R^n$. Recall from \eqref{halfspace_local} that the
function $x\mapsto x\cdot e_1=x_1$ attains its maximum
on $\ol\Omega$ only at $p=0$.

Our aim is to estimate the Fourier transform of $e^{Ax_1}f$
for $A\geq1$. Since
\[
 \big|e^{x\cdot\zeta}e^{x\cdot\eta}\big|
 =e^{x\cdot\re(\zeta+\eta)},
\]
we obtain the weight $e^{Ax_1}$ by taking
$\re(\zeta+\eta)=Ae_1$.

Accordingly, let
\begin{equation}\label{P_def}
 \cP=\left\{(\zeta,\eta)\in\C^n\times\C^n:
 \begin{array}{l}
 \zeta^2=\eta^2=0,\quad |\re\zeta|,|\re\eta|\geq L,\\
 \re(\zeta+\eta)\in[1,\infty)e_1
 \end{array}\right\}.
\end{equation}
We equip the closed subset $\cP$ of $\C^n\times\C^n$ with
the induced topology. We call $(\zeta,\eta)\in\cP$ an
\emph{admissible pair of frequencies}. For each such pair,
let $A=A(\zeta,\eta)$ and $t=t(\zeta,\eta)$ be given by
\begin{equation}\label{def_At}
 \re(\zeta+\eta)=Ae_1,\qquad
 t=\frac{|\re(\zeta-\eta)|}{A},\qquad A\geq1,\quad t\geq0.
\end{equation}

By Proposition~\ref{prop_cgo}, $\TT$ is continuous on $\cP$.
Furthermore, by \eqref{cgo_est} and \eqref{halfspace_local},
we have
\[
 |\TT(\zeta,\eta)|
 \leq C\int_\Omega e^{Ax_1}|f(x)|\dd x
 \leq C\|f\|_{L^1(\Omega)},\qquad (\zeta,\eta)\in\cP.
\]
Thus $\TT$ is bounded on $\cP$.

\noindent\textit{Exponential decay for small $t$.}
To apply \eqref{boundary_est}, we need to estimate the two
CGO solutions separately. By \eqref{def_At}, we have
\begin{equation}\label{distance}
 \left|\re\zeta-\tfrac A2e_1\right|
 =\left|\re\eta-\tfrac A2e_1\right|=\tfrac{At}2.
\end{equation}
Since $0\in\Gamma_0$, it follows from \eqref{halfspace_local}
that $x_1<0$ on the compact set $\p\Omega\setminus\Gamma_0$.
Thus we may take $c_0>0$ so small that $x_1\leq-4c_0$
on $\p\Omega\setminus\Gamma_0$.
Fix $0<d<1/8$ such that $2d\sup_{x\in\Omega}|x|\leq c_0$.
For $t\leq2d$, it follows from \eqref{distance}, the
Cauchy--Schwarz inequality and the choice of $d$ that
\[
 \max\{x\cdot\re\zeta,x\cdot\re\eta\}
 \leq \tfrac A2(x_1+t|x|)
 \leq \tfrac A2(x_1+c_0),\qquad x\in\ol\Omega.
\]
Let us write $\psi_1=\psi_1(\cdot,\zeta)$ and
$\psi_2=\psi_2(\cdot,\eta)$. By \eqref{cgo_est}, the preceding
bound and the choice of $c_0$, we have
\[
 \|\psi_j\|_{C(\ol\Omega)}\leq Ce^{c_0A/2},\qquad
 \|\psi_j\|_{C(\p\Omega\setminus\Gamma_0)}
 \leq Ce^{-3c_0A/2},\qquad j=1,2.
\]
Taking $w_j=\psi_j$ in \eqref{boundary_est} and using these
bounds, we obtain
\begin{equation}\label{small_t}
 |\TT(\zeta,\eta)|\leq C_0e^{-c_0A},\qquad
 (\zeta,\eta)\in\cP,\quad t\leq2d,
\end{equation}
where $C_0>0$ is independent of the admissible pair
$(\zeta,\eta)$.

\noindent\textit{Passage to large $t$.}
In Section~\ref{sec_local} we shall recover the Fourier
transform of $e^{Ax_1}f$ from $\TT(\zeta,\eta)$ by letting
$|\zeta|$ and $|\eta|$ tend to infinity while keeping
$\zeta+\eta$ fixed. Since $A$ is then fixed and
$|\zeta|=\sqrt2|\re\zeta|$ by the null condition, it follows
from \eqref{distance} that $t\to\infty$. We therefore seek an estimate of the form \eqref{small_t}
that holds uniformly for large $t$.

The following Phragm\'en--Lindel\"of principle for a nonlocal
$\bd$-inequality allows us to propagate the exponential
smallness in \eqref{small_t} from $d\leq t\leq2d$ to $t\geq2$. Here $\TT$ need not have the integral representation
\eqref{def_T_identity}. By a \emph{holomorphic disc in $\cP$} we mean a map
\[
 z\mapsto(\zeta(z),\eta(z))\in\cP,\qquad |z|<r,
\]
where $r>0$ and both $\zeta$ and $\eta$ are holomorphic.
We call $(\zeta(0),\eta(0))$ the \emph{center} of the disc.
For each $|z|<r$, let $A(z)$ and $t(z)$ be given by
\eqref{def_At} for the pair $(\zeta(z),\eta(z))$.
Notice that both $A(z)$ and $t(z)$ may vary along the disc.

\begin{proposition}\label{prop_annular}
Let $L\geq1$, $0<d<1/8$, and let $\TT:\cP\to\C$ be bounded
and continuous. For each $(\zeta,\eta)\in\cP$, let
\[
 B(\zeta,\eta)=\max\big\{|\TT(\widetilde\zeta,\widetilde\eta)|:
  (\widetilde\zeta,\widetilde\eta)\in\cP,\quad
  \re\widetilde\zeta=\re\zeta,\quad
  \re\widetilde\eta=\re\eta\big\}.
\]
Assume that the following conditions hold.

\noindent\textup{(i)} For each $r>0$ and each holomorphic disc
\[
 z\mapsto(\zeta(z),\eta(z))\in\cP,\qquad |z|<r,
\]
the function $z\mapsto\TT(\zeta(z),\eta(z))$ is of class $C^1$
in $|z|<r$ and satisfies
\begin{equation}\label{dbar_est}
 \big|\p_{\bar z} \TT(\zeta(z),\eta(z))\big|
 \leq C\left(\frac{|\zeta'(z)|}{|\zeta(z)|^2}
             +\frac{|\eta'(z)|}{|\eta(z)|^2}\right)B(\zeta(z),\eta(z))
\end{equation}
for all $|z|<r$ with $t(z)\geq d$, where $C>0$ is independent
of $r$, the disc and $z$.

\noindent\textup{(ii)} There exist $C_0,c_0>0$ such that
\begin{equation}\label{near}
 |\TT(\zeta,\eta)|\leq C_0e^{-c_0A}
\end{equation}
for all $(\zeta,\eta)\in\cP$ with $d\leq t\leq2d$.

Then there exist $C',c>0$ such that
\begin{equation}\label{far}
 |\TT(\zeta,\eta)|\leq C'e^{-cA}
\end{equation}
for all $(\zeta,\eta)\in\cP$ with $t\geq2$.
\end{proposition}

\begin{rem}
By the observation following Proposition~\ref{prop_cgo},
for fixed real parts the imaginary parts of $\widetilde\zeta$
and $\widetilde\eta$ range over a product of two spheres.
Thus the maximum defining $B(\zeta,\eta)$ is attained by
compactness and continuity of $\TT$.

Notice that the pairs $(\widetilde\zeta,\widetilde\eta)$
entering the definition of $B(\zeta(z),\eta(z))$ need not
belong to the image of the holomorphic disc in \textup{(i)}.
It is in this sense that the $\bd$-inequality
\eqref{dbar_est} is nonlocal.
\end{rem}

We shall prove Proposition~\ref{prop_annular} in
Section~\ref{sec_annular}.

\subsection{Completion of the proof of Proposition~\ref{prop_local}}\label{sec_local}
Let us now apply Proposition~\ref{prop_annular} to the function
$\TT$ defined by \eqref{def_T_identity}. We have already seen
that $\TT$ is bounded and continuous on $\cP$. Since
condition \textup{(ii)} follows from \eqref{small_t}, it
remains to verify condition \textup{(i)}.

\noindent\textit{The $\bd$-inequality.}
Let $z\mapsto(\zeta(z),\eta(z))$ be a holomorphic disc in $\cP$.
By Proposition~\ref{prop_cgo}, $\TT$ is of class $C^1$ along the
disc and we may differentiate under the integral sign. Writing
$\psi_1=\psi_1(\cdot,\zeta(z))$ and $\psi_2=\psi_2(\cdot,\eta(z))$,
we have
\[
 \p_{\bar z}\TT(\zeta(z),\eta(z))
 =\int_\Omega f\psi_2\,\p_{\bar z}\psi_1\dd x
 +\int_\Omega f\psi_1\,\p_{\bar z}\psi_2\dd x.
\]
Fix $z$ and write $(\zeta,\eta)=(\zeta(z),\eta(z))$. Applying
\eqref{cgo_dbar_est} to the first integral with $g=f\psi_2$, we
bound its modulus by
\[
 C\frac{|\zeta'(z)|}{|\zeta|^2}
 \max_{\substack{\widetilde\zeta\in\C^n,\ \widetilde\zeta^2=0\\
                 \re\widetilde\zeta=\re\zeta}}
 |\TT(\widetilde\zeta,\eta)|
 \leq C\frac{|\zeta'(z)|}{|\zeta|^2}B(\zeta,\eta).
\]
Indeed, $(\widetilde\zeta,\eta)$ is admissible and has the same
two real parts as $(\zeta,\eta)$. Applying \eqref{cgo_dbar_est}
to the second integral with $g=f\psi_1$ and adding the two bounds
gives \eqref{dbar_est}.
This proves \textup{(i)} of Proposition~\ref{prop_annular} without
any restriction on $t(z)$.

By Proposition~\ref{prop_annular}, we have
\begin{equation}\label{propagated}
 |\TT(\zeta,\eta)|\leq C'e^{-cA},\qquad
 (\zeta,\eta)\in\cP,\quad t\geq2,
\end{equation}
where $C',c>0$ are independent of the admissible pair
$(\zeta,\eta)$.

\noindent\textit{The Fourier estimate.}
Fix $A\geq1$ and $\xi\in\R^n$. To estimate
\[
 \wh{e^{Ax_1}f}(\xi)
 =\int_\Omega e^{Ax_1-\ii x\cdot\xi}f(x)\dd x,
\]
we shall construct admissible pairs $(\zeta,\eta)$ such that
$\zeta+\eta=Ae_1-\ii\xi$ and $t$ is arbitrarily large.
Indeed, for such pairs, it follows from \eqref{def_T_identity}
and \eqref{cgo_est} that
\begin{equation}\label{T_Fourier}
 \TT(\zeta,\eta)=\int_\Omega e^{Ax_1-\ii x\cdot\xi}f(x)
                   \mu_1(x,\zeta)\mu_2(x,\eta)\dd x.
\end{equation}

Let $e_2,e_3$, $Z=Ae_1-\ii\xi$ and $\delta\in\C$,
$\delta^2=-Z^2$, be as in Section~\ref{sec_free}.
Recall that $\xi=\xi_1e_1+\xi_2e_2$. We shall construct a family of pairs of null frequencies
$(\zeta_s,\eta_s)$, $s\geq0$, starting at the pair
\eqref{free_freq}, such that $\zeta_s+\eta_s=Z$ and
$t\to\infty$ as $s\to\infty$.

To this end, notice that the vector
\[
 V=\ii\xi_2e_1+(A-\ii\xi_1)e_2
\]
is orthogonal to $Z$ with respect to the complex bilinear
scalar product and satisfies $V^2=Z^2$.
For $s\geq0$, let
\begin{equation}\label{phases}
 \zeta_s=\tfrac12\big(Z+sV+\sqrt{1+s^2}\,\delta e_3\big),
 \qquad \eta_s=Z-\zeta_s.
\end{equation}
The three terms in the expression for $\zeta_s$ are
pairwise orthogonal and the sum of their squares is
\[
 Z^2+s^2V^2+(1+s^2)\delta^2=0.
\]
The same holds for $\eta_s$, since only the signs of the
last two terms change. Thus $\zeta_s^2=\eta_s^2=0$.
For a related parametrization in dimension three, see
\cite[Lemma~4.1]{Nov}.

Furthermore, by \eqref{phases},
\[
 \re\zeta_s\cdot e_2=\frac{As}{2},\qquad
 \re\eta_s\cdot e_2=-\frac{As}{2}.
\]
Hence, for $s\geq2L$, since $A\geq1$, we have
\[
 |\re\zeta_s|,|\re\eta_s|\geq\frac{As}{2}\geq L.
\]
Thus $(\zeta_s,\eta_s)$ is an admissible pair and,
by \eqref{def_At},
\[
 t=\frac{|\re(\zeta_s-\eta_s)|}{A}\geq s\geq2.
\]
It follows from \eqref{propagated} that
\begin{equation}\label{bound_onTT_exp_large_t}
 |\TT(\zeta_s,\eta_s)|\leq C'e^{-cA},\qquad s\geq2L.
\end{equation}

On the other hand, since $|\zeta_s|,|\eta_s|\to\infty$
as $s\to\infty$, it follows from \eqref{cgo_est} that
\[
 \mu_1(\cdot,\zeta_s)\mu_2(\cdot,\eta_s)
 \longrightarrow1\quad\text{in }C(\ol\Omega).
\]
Since $f\in L^1(\Omega)$ and $\zeta_s+\eta_s=Ae_1-\ii\xi$
is independent of $s$, we obtain from \eqref{T_Fourier} that
\[
 \lim_{s\to\infty}\TT(\zeta_s,\eta_s)
 =\wh{e^{Ax_1}f}(\xi).
\]
Letting $s\to\infty$ in \eqref{bound_onTT_exp_large_t},
we therefore conclude that
\[
 \big|\wh{e^{Ax_1}f}(\xi)\big|\leq C'e^{-cA},
 \qquad A\geq1,\quad \xi\in\R^n,
\]
where $C'$ and $c$ are independent of $A$ and $\xi$.

\noindent\textit{Conclusion of the local argument.}
Let $\varphi\in C_c^\infty(\{x_1>-c\})$. By Fourier
inversion and the preceding estimate, we have
\begin{equation}\label{eq_final_local}
 \left|\int_{\R^n}f\varphi\dd x\right|
 \leq Ce^{-cA}\|\wh{e^{-Ax_1}\varphi}\|_{L^1(\R^n)}
 =C\|\wh{e^{-A(x_1+c)}\varphi}\|_{L^1(\R^n)}.
\end{equation}
Since $x_1+c>0$ on the compact set $\supp\varphi$, we have
\[
 e^{-A(x_1+c)}\varphi\longrightarrow0
 \quad\text{in }\mathcal S(\R^n)\quad\text{as }A\to\infty.
\]
By continuity of the Fourier transform on $\mathcal S(\R^n)$
and the continuous inclusion $\mathcal S(\R^n)\hookrightarrow
L^1(\R^n)$, the right hand side of \eqref{eq_final_local}
tends to zero. Thus $f=0$ almost everywhere in $\{x_1>-c\}$.
Undoing the rigid motion and the Kelvin transformation,
we conclude that $f$ vanishes almost everywhere in
$\Omega$ near $p$.

\subsection{Global determination}\label{sec_global}
We now deduce Theorem~\ref{thm_density} from
Proposition~\ref{prop_local} by a standard Runge approximation
argument, cf.\ \cite[Section~2]{DKSU}.

\begin{proof}[Proof of Theorem~\ref{thm_density}]
Let $K$ be the support of the extension of $f$ by zero to $\R^n$.
By Proposition~\ref{prop_local}, $K\cap\Gamma=\emptyset$.
Fix $p\in\Gamma$ and let $U$ be the connected component of
$\R^n\setminus(K\cup(\p\Omega\setminus\Gamma))$ containing $p$.
Notice that $U$ meets both $\Omega$ and $\R^n\setminus\ol\Omega$,
and $U\cap\p\Omega\subset\Gamma$.

Suppose, to the contrary, that $K\cap\Omega\ne\emptyset$.
Since $U\cap\Omega$ is a nonempty proper open subset of the
connected set $\Omega$, we have $\emptyset\ne\p U\cap\Omega\subset K$.
Taking $x_0\in U\cap\Omega$ sufficiently close to a point of
$\p U\cap\Omega$, we have
$r=\operatorname{dist}(x_0,K)<\operatorname{dist}(x_0,\p\Omega)$.
Thus $B=B(x_0,r)\Subset\Omega$, $B\subset U$ and $\p B\cap K\ne\emptyset$.
Fix $p_0\in\p B\cap K$.

Let $D=\Omega\setminus\ol B$. Notice that $D$ is connected, since
a path in $\Omega$ joining two points of $D$ can be modified, if
necessary, along a slightly larger concentric sphere. To apply
Proposition~\ref{prop_local} in $D$ with $\p B$ in place of $\Gamma$,
we need to verify \eqref{H} in $D$ and transfer the integral
identity \eqref{identity} to $D$.

\noindent\textit{Verification of \eqref{H} in $D$.}
Replacing $B$, if necessary, by a smaller ball internally tangent
to $\p B$ at $p_0$, we may assume that \eqref{H} holds in $D$
for both potentials. Otherwise, for some $q\in\{q_1,q_2\}$
and a sequence of such balls $B_k$ shrinking to $p_0$, there would
exist $v_k\in H_0^1(\Omega\setminus\ol B_k)$ satisfying
$P_qv_k=0$ in $\Omega\setminus\ol B_k$ and $\|v_k\|_{L^2}=1$.
Extending $v_k$ by zero to $\Omega$, we have $v_k\in H_0^1(\Omega)$
and, by integration by parts,
\[
 \|\nabla v_k\|_{L^2(\Omega)}^2
 =-\re\int_\Omega q|v_k|^2\dd x\leq\|q\|_{L^\infty(\Omega)}.
\]
By weak compactness and Rellich's theorem
\cite[Theorem~7.22]{GT}, a subsequence converges weakly in
$H_0^1(\Omega)$ and strongly in $L^2(\Omega)$ to some $v$
with $\|v\|_{L^2(\Omega)}=1$. Let $\varphi\in C_c^\infty(\Omega\setminus\{p_0\})$.
Since the balls $B_k$ shrink to $p_0$, we have
$\varphi\in C_c^\infty(\Omega\setminus\ol B_k)$ for all
sufficiently large $k$. By the weak convergence in
$H_0^1(\Omega)$, we obtain
\[
 \int_\Omega(\nabla v\cdot\nabla\varphi+qv\varphi)\dd x
 =\lim_{k\to\infty}
 \int_\Omega(\nabla v_k\cdot\nabla\varphi+qv_k\varphi)\dd x
 =0.
\]
Thus $P_qv=0$ in $\Omega\setminus\{p_0\}$.

To see that $P_qv=0$ in $\Omega$, let $\varphi\in C_c^\infty(\Omega)$
and take $\rho\in C_c^\infty(\R^n)$ equal to one near zero. By scaling,
\[
 \left\|\varphi\,\rho\left(\frac{\cdot-p_0}{\eps}\right)\right\|_{H^1(\Omega)}
 \leq C_\varphi\eps^{n/2-1}\longrightarrow0
 \quad\text{as }\eps\to0,
\]
since $n\geq3$. Testing against $\varphi(1-\rho((\cdot-p_0)/\eps))$
and letting $\eps\to0$, we obtain $P_qv=0$ in $\Omega$,
contradicting \eqref{H}.

\noindent\textit{Runge approximation.}
Let $q\in\{q_1,q_2\}$ and let $w\in C^\infty(\ol D)$ satisfy $P_qw=0$ in $D$
and $w=0$ on $\p\Omega$. We shall approximate $w$ uniformly
on $K\subset\ol D$ by solutions of $P_qu=0$ in $\Omega$ with traces
in $C_c^\infty(\Gamma)$. Extend $w$ smoothly to $\ol\Omega$ and $q$ smoothly to $\R^n$. 
We claim that $P_qw$ belongs to the closure in $L^n(\Omega)$ of $\{(P_q\varphi)|_\Omega:\varphi\in C_c^\infty(U)\}$.
Indeed, suppose that $v\in L^{n/(n-1)}(\Omega)$ satisfies
\[
 \int_\Omega vP_q\varphi\dd x=0,\qquad \varphi\in C_c^\infty(U).
\]
As we use the bilinear pairing, the extension of $v$ by zero
satisfies $P_qv=0$ in $U$ in the sense of distributions.
Since $v=0$ in the nonempty open set $U\setminus\ol\Omega$,
elliptic regularity and unique continuation \cite{JK} give $v=0$ in $U$.
As $P_qw=0$ in $D$ and $B\subset U$, we have
$\int_\Omega vP_qw\dd x=\int_B vP_qw\dd x=0$. This proves the claim
by duality.

Given $\eps>0$, choose $\varphi\in C_c^\infty(U)$ such that
$\|P_q(w-\varphi)\|_{L^n(\Omega)}<\eps$. By \eqref{H}, there exists
$u\in C^\infty(\ol\Omega)$ satisfying $P_qu=0$ in $\Omega$ and
$u=-\varphi$ on $\p\Omega$. Since $U\cap\p\Omega\subset\Gamma$,
we have $u|_{\p\Omega}\in C_c^\infty(\Gamma)$. As $\varphi=0$ on $K$
and $w-\varphi-u=0$ on $\p\Omega$, \eqref{inverse} gives
\[
 \|w-u\|_{C(K)}\leq\|w-\varphi-u\|_{C(\ol\Omega)}
 \leq C\|P_q(w-\varphi)\|_{L^n(\Omega)}<C\eps.
\]

Let $w_j\in C^\infty(\ol D)$ satisfy $P_{q_j}w_j=0$ in $D$ and
$w_j=0$ on $\p\Omega$, $j=1,2$. For each $\eps>0$, let $u_j$
be the corresponding solutions in $\Omega$ constructed above.
Then $u_1u_2\to w_1w_2$ uniformly on $K$ as $\eps\to0$.
Since $f\in L^1(\Omega)$ is supported in $K$, \eqref{identity} gives
\[
 \int_D fw_1w_2\dd x
 =\lim_{\eps\to0}\int_\Omega fu_1u_2\dd x=0.
\]
As $\p B$ is a compact component of $\p D$, the condition
$w_j=0$ on $\p\Omega$ is equivalent to
$w_j|_{\p D}\in C_c^\infty(\p B)$. Applying Proposition~\ref{prop_local}
in $D$ with $\p B$ in place of $\Gamma$, we conclude that $f=0$
almost everywhere in $D$ near $p_0$. Since $f=0$ also in $B$ and
$\p B$ has measure zero, this contradicts $p_0\in K$.
\end{proof}

\section{Proof of Proposition~\ref{prop_annular}}\label{sec_annular}

Let $L,d$ and $\TT$ be as in Proposition~\ref{prop_annular}. We
shall propagate the estimate \eqref{near} from $d\leq t\leq 2d$
to $t\geq2$ by applying a maximum principle on holomorphic discs
in $\cP$. We use the notation \eqref{P_def}--\eqref{distance}.
In the application of Lemma~\ref{lem_max}, $A=A(0)$ and $t=t(0)$
are fixed, while $A(z)$ and $t(z)$ may vary along the disc.

\subsection{A quantitative maximum principle}\label{sec_max}

Let $F$ be a real-valued $C^2$ function in a neighborhood of zero.
If $U$ is holomorphic there and $U(0)\ne0$, then $\log|U|$ is
harmonic near zero. Thus, if $\Delta_z F(0)>0$, neither
$F+\log|U|$ nor $e^F|U|$ can attain a local maximum at zero.
Here $\Delta_z=4\p_z\p_{\bar z}$. We shall need a quantitative version
of this observation when $e^F|\p_{\bar z} U|$ is small.

\begin{lemma}\label{lem_max}
Let $d,r_0,\kappa,C>0$ be fixed and let $A\geq1$ and $t\geq d$
be parameters. Let $U=U(z;A,t)$ and $F=F(z;A,t)$ be of class
$C^1$ and $C^3$, respectively, in $|z|<r_0$, with $F$
real-valued. Suppose that
\begin{equation}\label{mp_hyp}
 \begin{gathered}
 e^F|U|\leq1,\qquad
 e^F|\p_{\bar z} U|\leq\frac{C}{At},\qquad |z|<r_0,\\[4pt]
 \|F\|_{C^3(|z|<r_0)}\leq CA,\qquad
 \p_z\p_{\bar z} F(0)\geq\frac{\kappa A}{\sqrt t}.
 \end{gathered}
\end{equation}
Then there exists $A_0\geq1$, depending only on $d,r_0,\kappa$
and $C$, such that
\[
 e^{F(0;A,t)}|U(0;A,t)|<1
\]
for all $A\geq A_0$ and $t\geq d$.
\end{lemma}

\begin{proof}
We suppress the dependence of $U$ and $F$ on $A$ and $t$.
Since $F$ is real-valued, Taylor's formula at zero gives,
for $|z|<r_0$,
\[
 F(z)=F(0)+2\re\big(\p_z F(0)z\big)
 +\re\big(\p_z^2 F(0)z^2\big)+\p_z\p_{\bar z}F(0)|z|^2+O(A|z|^3).
\]
Here the remainder is bounded in modulus by $C_1A|z|^3$,
where $C_1>0$ depends only on $C$ and, in particular, is
independent of $A$ and $t$. Indeed, this follows by applying
Taylor's formula with integral remainder to the function
$s\mapsto F(sz)$, $0\leq s\leq1$, and using the $C^3$
bound in \eqref{mp_hyp}.

Let us remove the harmonic terms in the Taylor expansion
of $F$. To this end, we introduce the holomorphic polynomial
\[
 P(z)=F(0)+2\p_z F(0)z+\p_z^2 F(0)z^2.
\]
It follows from \eqref{mp_hyp} that, for $|z|<r_0$,
\[
 F(z)-\re P(z)
 \geq\frac{\kappa A}{\sqrt t}|z|^2-C_1A|z|^3=\frac{A}{\sqrt t}|z|^2
 \big(\kappa-C_1\sqrt t\,|z|\big).
\]

Taking $r=(At)^{-1/2}$, we have $r\leq(Ad)^{-1/2}<r_0$
for $A$ sufficiently large. Furthermore, since
$r\sqrt t=A^{-1/2}$, we obtain, for $|z|\leq r$,
\begin{equation}\label{Taylor}
 F(z)-\re P(z)
 \geq\frac{A}{\sqrt t}|z|^2
 \left(\kappa-\frac{C_1}{\sqrt A}\right)
 \geq\frac{\kappa A}{2\sqrt t}|z|^2,
\end{equation}
provided that $A$ is sufficiently large, depending only
on $d,r_0,\kappa$ and $C$.

Notice that $P(0)=F(0)$ and $\p_{\bar z}(e^P U)=e^P\p_{\bar z} U$.
It follows from \eqref{mp_hyp} and \eqref{Taylor} that
\[
 \max_{|z|=r}|e^P U|
 \leq e^{-\kappa/(2t^{3/2})},
 \qquad
 \max_{|z|\leq r}|\p_{\bar z}(e^P U)|
 \leq\frac{C}{At}.
\]

Recall that if $v$ is of class $C^1$ in a neighborhood of the
closed disc $|z|\leq r$, then the Cauchy--Green formula gives
\[
 v(0)=\frac{1}{2\pi\ii}\int_{|z|=r}\frac{v(z)}{z}\dd z
 -\frac{1}{\pi}\int_{|z|<r}\frac{\p_{\bar z} v(z)}{z}\dd z_1\dd z_2,
 \qquad z=z_1+\ii z_2.
\]
Since $\int_{|z|<r}|z|^{-1}\dd z_1\dd z_2=2\pi r$, we obtain
\[
 |v(0)|\leq\max_{|z|=r}|v(z)|
 +2r\max_{|z|\leq r}|\p_{\bar z} v(z)|.
\]
Applying this estimate to $v=e^P U$, we get
\[
 e^{F(0)}|U(0)|
 \leq e^{-\kappa/(2t^{3/2})}+\frac{2Cr}{At}
 =e^{-\kappa/(2t^{3/2})}
 +\frac{2C}{A^{3/2}t^{3/2}}.
\]

Notice that our choice of $r$ gives the same power of $t$ in
the exponent and in the error term. Using the 
inequality $1-e^{-x}\geq xe^{-x}$ for $x\geq0$, we get,
for $t\geq d$,
\[
 1-e^{-\kappa/(2t^{3/2})}
 \geq\frac{\kappa}{2t^{3/2}}e^{-\kappa/(2d^{3/2})}.
\]
It follows that
\[
 e^{F(0)}|U(0)|
 \leq 1-\frac{1}{t^{3/2}}
 \left(\frac{\kappa}{2}e^{-\kappa/(2d^{3/2})}
 -\frac{2C}{A^{3/2}}\right).
\]
The expression in parentheses is positive for $A$ sufficiently
large, independently of $t$. This completes the proof.
\end{proof}

\subsection{Reduction to the maximum principle}\label{sec_reduction}

Since $\TT$ is bounded, we may divide it by
$\max\{C_0,\sup_{\cP}|\TT|\}$, with $C_0$ as in \eqref{near}.
This divides $B$ by the same constant and preserves \eqref{dbar_est}.
We may thus assume that
\begin{equation}\label{normalization}
 |\TT|\leq1\quad\text{on }\cP,\qquad
 |\TT|\leq e^{-c_0A}\quad\text{for }d\leq t\leq2d.
\end{equation}

For $R>1$ sufficiently large, let $F_R=F_R(\re\zeta,\re\eta)$
be a continuous real-valued weight on the set of admissible
pairs with $t\geq d$. We shall first use Lemma~\ref{lem_max}
to deduce \eqref{far} under the following three assumptions
on the weights $F_R$. We shall then construct the weights and
verify these assumptions in Sections~\ref{sec_weight}--\ref{sec_laplace}.

\noindent\textit{Assumption~\textup{1}.} For some fixed $\lambda>0$,
\begin{equation}\label{weight_bounds}
 F_R(\re\zeta,\re\eta)\leq c_0A\quad\text{for }t\geq d,\qquad
 \lim_{R\to\infty}F_R(\re\zeta,\re\eta)\geq\lambda A
 \quad\text{for }t\geq2.
\end{equation}
Here $c_0$ is as in \eqref{near}, and the limit is taken
with $(\zeta,\eta)\in\cP$ fixed.

\noindent\textit{Assumption~\textup{2}.} For each fixed $R$, the set
\[
 \{(\zeta,\eta)\in\cP:t\geq d,\ F_R(\re\zeta,\re\eta)\geq0\}
\]
is compact.

\noindent\textit{Assumption~\textup{3}.} There exist constants
$A_0\geq1$ and $r_0,C,\kappa>0$ with the following property.
For every sufficiently large $R$ and every admissible pair
$(\zeta,\eta)$ satisfying
\[
 t>2d,\qquad F_R(\re\zeta,\re\eta)>0,\qquad A\geq A_0,
\]
there exists a holomorphic disc
\[
 z\mapsto(\zeta(z),\eta(z))\in\cP,\qquad |z|<r_0,
\]
centered at $(\zeta,\eta)$, with $t(z)\geq d$ throughout the
disc. The restriction of the weight to this disc,
\[
 F(z)=F_R(\re\zeta(z),\re\eta(z)),
\]
is of class $C^3$ in $|z|<r_0$ and, writing $A=A(0)$ and
$t=t(0)$, we have
\begin{equation}\label{disc_estimates}
 \begin{gathered}
 \frac{|\zeta'(z)|}{|\zeta(z)|^2}
 +\frac{|\eta'(z)|}{|\eta(z)|^2}\leq\frac{C}{At},
 \qquad |z|<r_0,\\[4pt]
 \|F\|_{C^3(|z|<r_0)}\leq CA,\qquad
 \p_z\p_{\bar z}F(0)\geq\frac{\kappa A}{\sqrt t}.
 \end{gathered}
\end{equation}

Suppose now that Assumptions~1--3 hold. In view of
\eqref{weight_bounds}, it suffices to bound
\[
 M_R=\sup_{\substack{(\zeta,\eta)\in\cP\\ t\geq d}}
 e^{F_R(\re\zeta,\re\eta)}|\TT(\zeta,\eta)|
\]
independently of $R$. On the compact set in Assumption~2,
$e^{F_R}|\TT|$ is continuous and hence bounded. At all remaining
pairs with $t\geq d$ we have $F_R<0$ and therefore
$e^{F_R}|\TT|\leq1$ by \eqref{normalization}. Thus $M_R$ is
finite and, if $M_R>1$, the supremum is attained on the compact set.

Notice that all pairs entering the definition of $B(\zeta,\eta)$
have the same real parts and hence the same $t$ and $F_R$.
Maximizing over the imaginary parts, we obtain
\[
 e^{F_R(\re\zeta,\re\eta)}B(\zeta,\eta)\leq M_R,
 \qquad (\zeta,\eta)\in\cP,\quad t\geq d.
\]

Suppose that $M_R>1$ and let $(\zeta,\eta)$ be a maximizing
pair. By \eqref{normalization} and \eqref{weight_bounds},
$e^{F_R}|\TT|\leq1$ for $d\leq t\leq2d$. Thus at this pair
\[
 t>2d,\qquad F_R(\re\zeta,\re\eta)>0,\qquad
 1<M_R\leq e^{c_0A}.
\]
It remains to bound $A$ at the maximizing pair independently of $R$.

For $A\geq A_0$ we take the disc given by Assumption~3 and set
\[
 U(z)=\frac{\TT(\zeta(z),\eta(z))}{M_R},\qquad
 F(z)=F_R(\re\zeta(z),\re\eta(z)).
\]
We shall apply Lemma~\ref{lem_max} to $U$ and $F$ with the
fixed parameters $A=A(0)$ and $t=t(0)$. Since $t(z)\geq d$ throughout the disc,
the definition of $M_R$ and the choice of the center give
\[
 e^{F(z)}|U(z)|\leq1,\quad |z|<r_0,\qquad e^{F(0)}|U(0)|=1.
\]
By part~\textup{(i)} of Proposition~\ref{prop_annular},
$U$ is of class $C^1$. Let $C\geq1$ be a common constant in
\eqref{dbar_est} and \eqref{disc_estimates}. Using these estimates
and the above bound for $B$ at $(\zeta(z),\eta(z))$, we get
for $|z|<r_0$,
\[
 e^{F(z)}|\p_{\bar z}U(z)|
 \leq C\left(\frac{|\zeta'(z)|}{|\zeta(z)|^2}
           +\frac{|\eta'(z)|}{|\eta(z)|^2}\right)
       \frac{e^{F(z)}B(\zeta(z),\eta(z))}{M_R}
 \leq\frac{C^2}{A(0)t(0)}.
\]
Together with the last two estimates in \eqref{disc_estimates},
this gives \eqref{mp_hyp} with $C^2$ in place of $C$.

For $A$ sufficiently large, Lemma~\ref{lem_max} now gives
$e^{F(0)}|U(0)|<1$, contrary to the equality at the center.
Since the lower bound on $A$ in the lemma depends only on
$d,r_0,\kappa$ and $C^2$, we conclude, increasing $A_0$ if
necessary, that $A<A_0$ independently of $R$. Thus
$M_R\leq e^{c_0A_0}$, which also holds when $M_R\leq1$.

Fixing an admissible pair with $t\geq2$ and letting $R\to\infty$
in $e^{F_R}|\TT|\leq e^{c_0A_0}$, we obtain by
\eqref{weight_bounds} that $|\TT|\leq e^{c_0A_0}e^{-\lambda A}$.
Undoing the normalization gives \eqref{far}.

It remains to verify Assumptions~1--3.

\subsection{The choice of the weight}\label{sec_weight}

Let us first construct weights satisfying Assumptions~1 and~2
of Section~\ref{sec_reduction}. The weight $\lambda A$,
$0<\lambda\leq c_0$, satisfies Assumption~1. However, it is
positive on the entire unbounded set of admissible pairs with
$t\geq d$, so that Assumption~2 fails. Furthermore, since
$A(z)=\re(\zeta(z)+\eta(z))\cdot e_1$ is harmonic on every
holomorphic disc in $\cP$, the last inequality in
\eqref{disc_estimates} cannot hold for this weight.
To obtain this inequality, we take
$\lambda Ae^{K/\sqrt t}$ as the leading term of the weight,
where $K\geq4$ will be chosen in Section~\ref{sec_laplace}
depending only on $d$.

Let $y=\re(\zeta-\eta)/A$, so that $t=|y|$. By \eqref{def_At}
and the null conditions,
\begin{equation}\label{pair}
 \re\zeta=\tfrac A2(e_1+y),\qquad \re\eta=\tfrac A2(e_1-y),\qquad
 |\zeta|^2+|\eta|^2=A^2(1+t^2).
\end{equation}
The last equality follows from the parallelogram identity,
using $|\zeta|^2=2|\re\zeta|^2$ and similarly for $\eta$.
By the first two equalities in \eqref{pair}, specifying $A$ and
$y$ is equivalent to specifying $\re\zeta$ and $\re\eta$.
We shall therefore write $F_R=F_R(A,y)$.

We shall construct discs with $|\zeta'(z)|+|\eta'(z)|\leq CAt$.
For the first estimate in \eqref{disc_estimates} it will
therefore suffice to have $|\zeta(z)|,|\eta(z)|\asymp At$
throughout the disc. Let us first consider the center. By
\eqref{pair}, $\max(|\zeta|,|\eta|)\asymp At$ for $t\geq d$,
but one of the lengths may be small compared with the other
near $y=\pm e_1$. To control their ratio, let
\begin{equation}\label{G_def}
 G=\left(1+\log\frac{|\zeta|^2+|\eta|^2}{2|\zeta||\eta|}\right)^{1/2}
  =\left(1+\log\frac{1+t^2}{|e_1+y|\,|e_1-y|}\right)^{1/2}.
\end{equation}
Since $|\re\zeta|,|\re\eta|\geq L$, we have $y\ne\pm e_1$
by \eqref{pair}. Thus $G$ is well defined and depends smoothly
on $y$. By the arithmetic--geometric mean inequality, $G\geq1$.
Let $\lambda=c_0e^{-K/\sqrt d}$. For $R\geq4K^2$ and $t\geq d$,
we set
\begin{equation}\label{weight}
 F_R(A,y)=\lambda A\left(e^{K/\sqrt t}-\frac{G}{\sqrt t}
             -\frac{2\log(t/d)}{\log R}-\frac{\log A}{R}\right).
\end{equation}

Since $G\to\infty$ as $y\to\pm e_1$, the term involving $G$
excludes a neighborhood of these points from $\{F_R\geq0\}$.
As $t\to\infty$, $G\to1$ and $G/\sqrt t$ is of the same order
as $e^{K/\sqrt t}-1$. For fixed $R$, the last two terms in
\eqref{weight} bound $t$ and $A$, respectively, on
$\{F_R\geq0\}$. For each fixed pair these terms tend to zero
as $R\to\infty$.

Since $t\geq d$ and $A\geq1$, all three terms subtracted in
\eqref{weight} are nonnegative. Thus
\[
 F_R(A,y)\leq\lambda Ae^{K/\sqrt t}\leq c_0A,\qquad t\geq d.
\]
For $t\geq2$, Cauchy--Schwarz gives
$|e_1+y|\,|e_1-y|\geq |(e_1+y)\cdot(e_1-y)|=t^2-1$.
Since $(1+t^2)/(t^2-1)\leq5/3$, it follows from \eqref{G_def}
that $G\leq\sqrt{1+\log(5/3)}<2$. Using $e^x\geq1+x$, we obtain
\begin{equation}\label{weight_limit}
 \lim_{R\to\infty}F_R(A,y)
 =\lambda A\left(e^{K/\sqrt t}-\frac G{\sqrt t}\right)
 \geq\lambda A\left(1+\frac{K-G}{\sqrt t}\right)
 \geq\lambda A,\qquad t\geq2.
\end{equation}
This verifies Assumption~1.

Suppose now that $F_R\geq0$. Each of the three terms subtracted
in \eqref{weight} is then bounded by $e^{K/\sqrt t}$. In particular,
$G\leq\sqrt t\,e^{K/\sqrt t}\leq\sqrt2\,e^{K/\sqrt t}$ for
$d\leq t\leq2$. Together with $G<2$ for $t\geq2$, this gives
\begin{equation}\label{G_bound}
 G\leq2e^{K/\sqrt t}.
\end{equation}
In particular, $G\leq2e^{K/\sqrt d}$. Since the argument of
the logarithm in \eqref{G_def} is the arithmetic mean of
$|\zeta|/|\eta|$ and $|\eta|/|\zeta|$, both ratios are bounded
independently of $R$. By \eqref{pair}, $|\zeta|,|\eta|\asymp At$.

If $t\geq R$, then $e^{K/\sqrt t}\leq e^{1/2}<2$ whereas
$2\log(t/d)/\log R>2$, a contradiction. Also,
$(\log A)/R\leq e^{K/\sqrt t}$. We have thus shown that
\begin{equation}\label{compact}
 F_R\geq0\quad\Longrightarrow\quad
 t<R,\qquad \log A\leq R e^{K/\sqrt d},\qquad
 |\zeta|,|\eta|\asymp At.
\end{equation}
For each fixed $R$, the bounds on $t$ and $A$ in \eqref{compact}
together with \eqref{pair} show that the set in Assumption~2
is bounded. It is closed since $\cP$ is closed and $t$ and
$F_R$ are continuous on their respective domains. This verifies
Assumption~2.

To verify Assumption~3 we shall use that the constants in the
comparison $|\zeta|,|\eta|\asymp At$ in \eqref{compact} depend
only on $d$ and $K$. We shall construct the disc for any
admissible pair with $t>2d$, $F_R>0$ and $A$ sufficiently large.

\subsection{The choice of the tangent vector}\label{sec_tangent}

Fix such a pair $(\zeta,\eta)$. We need the lower bound in
\eqref{disc_estimates} only at the center. Since $F_R$ is smooth and $\re\zeta(z)$ and $\re\eta(z)$
are harmonic, the terms involving their second derivatives
vanish upon applying the chain rule to compute $\Delta_z F$.
Thus $\Delta_z F(0)$ depends only on the center of the disc
and its tangent vector $(\zeta'(0),\eta'(0))$.
We shall therefore choose the tangent vector first.

On a holomorphic disc centered at $(\zeta,\eta)$ we write
$A=A(0)$, $y=y(0)$ and $t=t(0)$, where
$y(z)=\re(\zeta(z)-\eta(z))/A(z)$ and $t(z)=|y(z)|$. Let
\[
 2\p_z A(0)=Ah,\qquad 2\p_z y(0)=tw,\qquad
 h\in\C,\quad w\in\C^n.
\]
Differentiating \eqref{pair} and using
$2\p_z\re\zeta(z)=\zeta'(z)$ and similarly for $\eta$, we get
\begin{equation}\label{velocities}
 \zeta'(0)=h\re\zeta+\tfrac{At}2 w,\qquad
 \eta'(0)=h\re\eta-\tfrac{At}2 w.
\end{equation}
The two null conditions give
$\zeta\cdot\zeta'(0)=\eta\cdot\eta'(0)=0$. Since
$\zeta\cdot\re\zeta=\zeta\cdot(\zeta+\ol\zeta)/2=|\zeta|^2/2$,
and similarly for $\eta$, we obtain
\begin{equation}\label{variation}
 h=-\frac{At\,\zeta\cdot w}{|\zeta|^2}
   =\frac{At\,\eta\cdot w}{|\eta|^2}.
\end{equation}
If $A(z)$ were constant on the disc, we would have $h=0$ and
hence $\zeta\cdot w=\eta\cdot w=0$. Allowing $A(z)$ to vary, we
see that the two expressions for $h$ agree precisely when
\begin{equation}\label{E_def}
 w\in E=\left\{u\in\C^n:
 \left(\frac{\zeta}{|\zeta|^2}+\frac{\eta}{|\eta|^2}\right)
 \cdot u=0\right\}.
\end{equation}

Conversely, for any $w\in E$ and $h$ given by \eqref{variation},
the vectors in \eqref{velocities} satisfy both linearized null
conditions. Since $E$ is the kernel of a single linear form,
we may take $|w|=1$, thus prescribing $|2\p_z y(0)|=t$.
By \eqref{variation} and \eqref{pair},
\begin{equation}\label{h_bound}
 |h|\leq\frac{At}{\max(|\zeta|,|\eta|)}\leq\sqrt2.
\end{equation}

To choose $w$, let us compute the Laplacian of
$A(z)\varphi(t(z))$ at zero for a real-valued $C^2$ function
$\varphi$ of one variable. We write
$\nabla_z=(\p_{z_1},\p_{z_2})$, where $z=z_1+\ii z_2$.
For a real-valued function $u$, $|\nabla_z u|=2|\p_z u|$.
Since $A(z)$ is harmonic, the product and chain rules give
\[
 \Delta_z\big(A\varphi(u)\big)
 =\varphi'(u)\Delta_z(Au)+A\varphi''(u)|\nabla_z u|^2
\]
for any real-valued $C^2$ function $u$ on the disc with values
in the domain of $\varphi$. Here we have omitted the argument $z$.

Let us first take $\varphi(s)=s^2$. Applying the above identity
to each component of $y$ and using the harmonicity of
$Ay=\re(\zeta-\eta)$, we obtain at zero
\[
 \Delta_z(At^2)=2A\sum_{j=1}^n|\nabla_z y_j|^2=2At^2,
\]
since $2\p_z y(0)=tw$ and $|w|=1$. As $t(z)>0$ near zero,
we may also take $u=t$ in the same identity to get
\[
 \Delta_z(At^2)=2t\Delta_z(At)+2A|\nabla_z t|^2.
\]
Differentiating $t^2=y\cdot y$ at zero, we get
$2\p_z t(0)=y\cdot w$. Thus $|\nabla_z t(0)|=|y\cdot w|$ and
\[
 \Delta_z(At)=At\left(1-\frac{|y\cdot w|^2}{t^2}\right)
 \quad\text{at }z=0.
\]
Returning to an arbitrary $\varphi$ and taking $u=t$, we conclude
that
\begin{equation}\label{radial}
 \frac1A\left.\Delta_z\big(A(z)\varphi(t(z))\big)\right|_{z=0}
 =t^2\varphi''(t)\frac{|y\cdot w|^2}{t^2}
  +t\varphi'(t)\left(1-\frac{|y\cdot w|^2}{t^2}\right).
\end{equation}
For $\varphi(t)=e^{K/\sqrt t}$ we have $\varphi''>0$ and
$\varphi'<0$. We are thus led to maximize $|y\cdot w|$ over
the unit vectors in $E$. This also minimizes
$\Delta_z(A\log(t/d))$ at zero, a term which enters $\Delta_z F$
with a negative sign.

Let $\pi_E$ be the Hermitian orthogonal projection onto $E$.
Since $y$ is real, for every unit vector $w\in E$ we have
$|y\cdot w|=|\langle w,\pi_E y\rangle|\leq|\pi_E y|$.
If $\pi_E y\ne0$, equality holds for $w=\pi_E y/|\pi_E y|$. We claim that
\begin{equation}\label{projection}
 \frac{|\pi_E y|^2}{t^2}\geq\frac{1}{2(1+t^{-2})}.
\end{equation}

To prove \eqref{projection}, observe that the vector defining
$E$ in \eqref{E_def} is the sum of two null vectors. Their
difference is orthogonal to their sum with respect to the
bilinear dot product. We thus introduce
\begin{equation}\label{normal}
 N_\pm=At\left(\frac{\zeta}{|\zeta|^2}
              \ \pm\ \frac{\eta}{|\eta|^2}\right).
\end{equation}
We have $N_+\cdot N_-=0$, so that $N_-\in E$. Let us observe
that
\[
 \frac{|\zeta||\eta|}{At}|\re N_\pm|
 =\left|\frac{|\eta|}{|\zeta|}\re\zeta
       \ \pm\ \frac{|\zeta|}{|\eta|}\re\eta\right|
 =|\re(\zeta\pm\eta)|.
\]
Indeed, since $|\zeta|=\sqrt2|\re\zeta|$ and similarly for
$\eta$, the two factors interchange the lengths of $\re\zeta$
and $\re\eta$ and preserve their scalar product. In particular,
\[
 |\re N_+|=\frac{A^2t}{|\zeta||\eta|}>0,
\]
so that $\ol{N_+}$ is a nonzero Hermitian normal to $E$.
Using the parallelogram identity in \eqref{normal} and
recalling \eqref{pair}, we obtain
\begin{equation}\label{normal_lengths}
 \frac{|\re N_-|^2}{|N_-|^2+|N_+|^2}
 =\frac{|\re(\zeta-\eta)|^2}{2(|\zeta|^2+|\eta|^2)}
 =\frac{1}{2(1+t^{-2})}.
\end{equation}

In view of \eqref{normal_lengths}, it suffices to show that
\[
 |\re N_-|^2\leq\frac{|\pi_E y|^2}{t^2}
                     \big(|N_-|^2+|N_+|^2\big).
\]
To this end we estimate the components of $\re N_-$ parallel
and perpendicular to $y$ separately. Since $N_-\in E$, the
parallel component satisfies
\[
 \frac{|y\cdot\re N_-|}{t}\leq\frac{|y\cdot N_-|}{t}
 \leq\frac{|\pi_E y|}{t}|N_-|.
\]
For the perpendicular component, write $u_\perp$ for the
orthogonal projection of $u\in\C^n$ onto $y^\perp$. Since
$\re(\zeta-\eta)=Ay$, we have
$(\re\zeta)_\perp=(\re\eta)_\perp$. Thus \eqref{normal} gives
\[
 (\re N_-)_\perp=
 \frac{|\eta|^2-|\zeta|^2}{|\eta|^2+|\zeta|^2}(\re N_+)_\perp,
 \qquad
 |(\re N_-)_\perp|\leq |(N_+)_\perp|.
\]
To estimate $|(N_+)_\perp|$, we use that $\ol{N_+}$ is normal
to $E$. Indeed, since $y$ is real, projecting $N_+$ onto
$y^\perp$ and $y$ onto $E$, respectively, gives
\[
 \frac{|(N_+)_\perp|^2}{|N_+|^2}
 =1-\frac{|y\cdot N_+|^2}{t^2|N_+|^2}
 =\frac{|\pi_E y|^2}{t^2}.
\]
It follows that $|(\re N_-)_\perp|\leq|\pi_E y|\,|N_+|/t$.
Adding the squares of the two estimates gives \eqref{projection}
in view of \eqref{normal_lengths}.

We now take
\[
 w=\frac{\pi_E y}{|\pi_E y|},\qquad
 h=-\frac{At\,\zeta\cdot w}{|\zeta|^2}.
\]
Thus \eqref{variation} holds and
\[
 \frac{|y\cdot w|^2}{t^2}=\frac{|\pi_E y|^2}{t^2}
 \geq\frac{1}{2(1+t^{-2})}.
\]
With $w$ and $h$ so chosen, we prescribe the tangent vector
$(\zeta'(0),\eta'(0))$ by \eqref{velocities}.

\subsection{Construction of the holomorphic disc}\label{sec_disc}

Let us now construct a holomorphic disc centered at
$(\zeta,\eta)$ with this tangent vector and with radius
independent of $(\zeta,\eta)$ and $R$.

The last $n-1$ components of $\zeta(z)+\eta(z)$ are holomorphic
with vanishing real parts and hence constant. Thus the sum must
be of the form $\zeta+\eta+AH(z)e_1$, where $H$ is holomorphic
and $H(0)=0$. Since $\re\zeta+\re\eta=Ae_1$, we are led to write
\begin{equation}\label{disc}
 \begin{aligned}
 \zeta(z)&=\zeta+H(z)\re\zeta+\tfrac{At}2 V(z),\\
 \eta(z)&=\eta+H(z)\re\eta-\tfrac{At}2 V(z),
 \end{aligned}
\end{equation}
where $V$ is holomorphic with values in $\C^n$ and $V(0)=0$.
Here $At=A(0)t(0)$ is fixed. Taking real parts in the sum
and the difference gives
\begin{equation}\label{disc_parameters}
 A(z)=A(1+\re H(z)),\qquad
 y(z)=y+\frac{t\re V(z)}{1+\re H(z)}.
\end{equation}

Taking $H(z)=zh$ and $V(z)=zw$ gives \eqref{velocities}.
The linearized null conditions hold, so the errors in the two
null equations are of order $z^2$. To remove them, we keep
$H$ as an unknown and set
\[
 V(z)=zw+g(z)v,\qquad g(0)=0,
\]
where $g$ is a second scalar holomorphic function and the unit
vector $v\in\C^n$ will be chosen below.

Regard $z,H,g$ as independent complex variables and put
$V=zw+gv$. Expanding the null conditions in \eqref{disc},
dividing by $|\zeta|^2$ and $|\eta|^2$, respectively, and
using \eqref{variation}, we obtain
\begin{equation}\label{first_null}
 \begin{aligned}
 H-hz+\frac{At\,\zeta\cdot v}{|\zeta|^2}g
 +\frac{(H\re\zeta+\tfrac{At}2 V)^2}{|\zeta|^2}&=0,\\
 H-hz-\frac{At\,\eta\cdot v}{|\eta|^2}g
 +\frac{(H\re\eta-\tfrac{At}2 V)^2}{|\eta|^2}&=0.
 \end{aligned}
\end{equation}
In the difference of these equations both $H-hz$ and $H^2/2$
cancel. Recalling \eqref{normal}, we get
\[
 N_+\cdot V+H(\re N_+)\cdot V
 +\frac{(At)^2}{4}\left(\frac1{|\zeta|^2}
                     -\frac1{|\eta|^2}\right)V^2=0.
\]
Since $w\in E$, the linear term is $g(N_+\cdot v)$. We take
$v=\ol{N_+}/|N_+|$, so that $N_+\cdot v=|N_+|$ is as large
as possible in modulus. Although $|N_+|$ may be small, it is
nonzero and cancels from all three terms.
Indeed, $\re N_+=|N_+|\re v$ and by \eqref{normal},
\[
 (At)^2\left(\frac1{|\zeta|^2}-\frac1{|\eta|^2}\right)
 =\re(\ol{N_+}\cdot N_-)=|N_+|\re(v\cdot N_-).
\]
Dividing by $|N_+|$, we obtain
\begin{equation}\label{second_null}
 g+H(\re v)\cdot V+\tfrac14\re(v\cdot N_-)\,V^2=0.
\end{equation}
We may thus replace the second equation in \eqref{first_null}
by \eqref{second_null}. The two left hand sides are holomorphic
polynomials in $z,H,g$, since the real parts involve only fixed
coefficients. They vanish at $(z,H,g)=(0,0,0)$, where their
Jacobian matrix with respect to $(H,g)$ is
\[
 \begin{pmatrix}
  1 & \dfrac{At\,\zeta\cdot v}{|\zeta|^2}\\[5pt]
  0 & 1
 \end{pmatrix}.
\]

Let us check that the holomorphic implicit function theorem
applies uniformly. By \eqref{compact}, $At/|\zeta|$ and
$At/|\eta|$ are uniformly bounded, and hence so is $|N_-|$.
As $|w|=|v|=1$ and $|h|\leq\sqrt2$, the coefficients of the
two polynomials range over a set with compact closure.
For every limiting system the origin is still a solution and
the Jacobian determinant there is one. Applying the theorem
with the coefficients as parameters and taking a finite
covering of this closure, we obtain uniformly bounded holomorphic
solutions $H(z),g(z)$ on a fixed disc, with $H(0)=g(0)=0$.

Differentiating \eqref{second_null} at zero gives $g'(0)=0$,
and the first equation in \eqref{first_null} then gives
$H'(0)=h$. Thus $V'(0)=w$, as desired, and \eqref{disc_parameters}
gives $2\p_z A(0)=Ah$ and $2\p_z y(0)=tw$.

By Cauchy's estimates, $H$ and $g$ are uniformly bounded in
$C^3$ on a smaller fixed disc, where we may assume $|H|\leq1/2$.
By \eqref{compact}, \eqref{disc} and \eqref{disc_parameters},
the functions
\[
 \frac{A(z)}A,\qquad \frac{y(z)}t,\qquad
 \frac{\zeta(z)}{At},\qquad \frac{\eta(z)}{At}
\]
are uniformly bounded in $C^3$ and their lengths at zero are
bounded away from zero uniformly. By the first derivative bounds
we may thus choose $r_0>0$ independent of $(\zeta,\eta)$ and
$R$ so that for $|z|<r_0$,
\begin{equation}\label{disc_size}
 \tfrac A2\leq A(z)\leq 2A,\qquad
 \tfrac t2\leq t(z)\leq 2t,\qquad
 |\zeta(z)|,|\eta(z)|\asymp At.
\end{equation}
Since $t>2d$, we have $t(z)>d$. Furthermore,
$A(z)\geq A/2\geq1$ for $A\geq2$. By nullity,
$|\re\zeta(z)|=|\zeta(z)|/\sqrt2\geq At/C\geq 2dA/C$
and similarly for $\eta(z)$. Thus for $A$ sufficiently large
depending only on $d,K$ and $L$, the disc takes values in
$\cP$. The derivative bound $|\zeta'(z)|+|\eta'(z)|\leq CAt$
and \eqref{disc_size} give
\begin{equation}\label{disc_speed}
 \frac{|\zeta'(z)|}{|\zeta(z)|^2}
 +\frac{|\eta'(z)|}{|\eta(z)|^2}\leq\frac{C}{At}.
\end{equation}

For the restriction of the weight \eqref{weight} to the disc,
\begin{equation}\label{disc_weight}
 F(z)=F_R(\re\zeta(z),\re\eta(z))=F_R(A(z),y(z)),
\end{equation}
we claim that
\begin{equation}\label{C3}
 \|F\|_{C^3(|z|<r_0)}\leq CA,
\end{equation}
where $C$ may also depend on $c_0$. Indeed, by the preceding
$C^3$ bounds and \eqref{disc_size}, the ratios $A(z)/A$,
$t(z)/t$ and $|\zeta(z)|/|\eta(z)|$ are uniformly bounded in
$C^3$ and bounded away from zero. Thus $G(z)$ and $t(z)^{-1/2}$
are uniformly bounded in $C^3$ by \eqref{G_def} and $t>2d$.
For the logarithmic terms in \eqref{weight}, write
\[
 \log(t(z)/d)=\log(t/d)+\log(t(z)/t),\qquad
 \log A(z)=\log A+\log(A(z)/A).
\]
By \eqref{compact}, $\log(t/d)/\log R$ and $(\log A)/R$ are
bounded. The logarithms of the ratios have uniform $C^3$
bounds. This proves \eqref{C3}, using $F_R>0$ only at the center.

\subsection{Strict subharmonicity at the center of the disc}\label{sec_laplace}

It remains to verify the last inequality in \eqref{disc_estimates}. We
shall show that with $K=5d^{-3/2}$ we have
\begin{equation}\label{strict}
 \p_z\p_{\bar z} F(0)\geq\frac{\lambda A}{4\sqrt t}.
\end{equation}
In the estimates below all $z$-derivatives are evaluated at zero.
Under a differential operator we suppress the argument $z$ of
$A(z)$, $t(z)$ and $G(z)$. Elsewhere $A$, $t$ and $G$ denote
their values at zero.
The radius $r_0$ and the constant in \eqref{C3} may depend
on $K$, whereas \eqref{h_bound} and \eqref{projection} are
independent of $K$.

Let us first estimate the Laplacian of the leading term in
\eqref{weight}. For $\varphi(t)=e^{K/\sqrt t}$ we have
\[
 t\varphi'(t)=-\frac{K}{2\sqrt t}\varphi(t),\qquad
 t^2\varphi''(t)=\frac{K}{4\sqrt t}
 \left(3+\frac K{\sqrt t}\right)\varphi(t).
\]
It follows from \eqref{radial} that
\[
 \frac1A\Delta_z\left(Ae^{K/\sqrt t}\right)
 =\frac{Ke^{K/\sqrt t}}{4\sqrt t}
 \left(\left(5+\frac K{\sqrt t}\right)\frac{|y\cdot w|^2}{t^2}-2\right).
\]
Our choice of $K$ gives $K/\sqrt t\geq5/t^2$ for $t\geq d$.
Thus, by the choice of $w$ and \eqref{projection},
\[
 \left(5+\frac K{\sqrt t}\right)\frac{|y\cdot w|^2}{t^2}
 \geq 5(1+t^{-2})\frac{|\pi_E y|^2}{t^2}\geq\frac52.
\]
Consequently,
\begin{equation}\label{laplace}
 \Delta_z\left(Ae^{K/\sqrt t}\right)
 \geq\frac K8\,\frac{Ae^{K/\sqrt t}}{\sqrt t}.
\end{equation}

Since the remaining three terms in \eqref{weight} are subtracted,
we need upper bounds for their Laplacians. For the term involving
$G$ we use the inequality
\begin{equation}\label{product}
 2\frac{\Delta_z(AG/\sqrt t)}{AG/\sqrt t}
 \leq\frac{\Delta_z(A^2/t)}{A^2/t}+\frac{\Delta_z(G^2)}{G^2}.
\end{equation}
Indeed, the function
\[
 \left(\frac{A(z)}{A(0)}\sqrt{\frac{t(0)}{t(z)}}
                   -\frac{G(z)}{G(0)}\right)^2
\]
has a minimum at zero. Expanding the square and using the
nonnegativity of its Laplacian there gives \eqref{product}.
This explains the square root in \eqref{G_def}. It suffices to
bound $\Delta_z(G^2)$ from above, without estimating the first
derivatives of $G$.

For the first term on the right of \eqref{product}, we apply
\eqref{radial} with $\varphi(t)=1/t$ to obtain
\[
 \frac{\Delta_z(A/t)}{A/t}=3\frac{|y\cdot w|^2}{t^2}-1\leq2.
\]
Writing $A^2/t=A(A/t)$ and using $\Delta_z A=0$, we get
\[
 \begin{aligned}
 \frac{\Delta_z(A^2/t)}{A^2/t}
 &=\frac{\Delta_z(A/t)}{A/t}
  +2\frac{\nabla_z A}{A}\cdot
      \left(\frac{\nabla_z A}{A}-\frac{\nabla_z t}{t}\right)\\
 &\leq 2+2\sqrt2(\sqrt2+1)\leq10.
 \end{aligned}
\]
Here we used $|\nabla_z A|=A|h|\leq\sqrt2 A$ by \eqref{h_bound}
and $|\nabla_z t|=|y\cdot w|\leq t$ by Section~\ref{sec_tangent}.

To estimate $\Delta_z(G^2)$, recall from Section~\ref{sec_tangent}
that $\Delta_z(At^2)=2At^2$ at zero.
In view of \eqref{pair} we can write \eqref{G_def} in the form
\[
 G(z)^2=1+\log A(z)+\log\big(A(z)(1+t(z)^2)\big)
               -\log|\zeta(z)|-\log|\eta(z)|-\log 2.
\]
Since $A(z)$ is positive and harmonic, $\log A(z)$ is superharmonic.
Furthermore, $\log|\zeta(z)|$ and $\log|\eta(z)|$ are subharmonic
since $\zeta(z)$ and $\eta(z)$ are holomorphic. It follows that
\[
 \Delta_z(G^2)\leq\Delta_z\log\big(A(1+t^2)\big)
 \leq\frac{\Delta_z\big(A(1+t^2)\big)}{A(1+t^2)}
 =\frac{2t^2}{1+t^2}\leq2.
\]
As $G\geq1$, we obtain from \eqref{product} and \eqref{G_bound}
that
\begin{equation}\label{correction}
 \Delta_z\left(\frac{AG}{\sqrt t}\right)
 \leq 6\frac{AG}{\sqrt t}
 \leq 12\frac{Ae^{K/\sqrt t}}{\sqrt t}.
\end{equation}

Finally, applying \eqref{radial} with $\varphi(t)=\log(t/d)$ and
using \eqref{projection} once more, we get
\[
 \frac1A\Delta_z\big(A\log(t/d)\big)
 =1-2\frac{|y\cdot w|^2}{t^2}
 \leq1-\frac1{1+t^{-2}}=\frac1{1+t^2}.
\]
For the last term we use the harmonicity of $A$ and
\eqref{h_bound} to obtain
\[
 \frac1A\Delta_z(A\log A)=\frac{|\nabla_z A|^2}{A^2}=|h|^2\leq2.
\]
Combining these estimates with \eqref{laplace} and
\eqref{correction}, we have
\[
 \begin{aligned}
 \frac{\Delta_z F(0)}{\lambda A}
 &\geq\left(\frac K8-12\right)\frac{e^{K/\sqrt t}}{\sqrt t}
       -\frac2{(1+t^2)\log R}-\frac2R\\
 &\geq\frac1{\sqrt t}
 \left(\left(\frac K8-12\right)e^{K/\sqrt t}
        -\frac2{\log R}-\frac2{\sqrt R}\right).
 \end{aligned}
\]
In the last inequality we used $\sqrt t\leq1+t^2$ and $t<R$
from \eqref{compact}. Since $d<1/8$, we have $K=5d^{-3/2}>112$
and hence $K/8-12>2$. Also, $2/\log R+2/\sqrt R\leq1$ for
$R\geq4K^2$. This proves \eqref{strict} since
$\Delta_z=4\p_z\p_{\bar z}$.

With $K=5d^{-3/2}$ fixed, \eqref{disc_speed}, \eqref{C3} and
\eqref{strict} give \eqref{disc_estimates} on the same disc
with $\kappa=\lambda/4$. The radius $r_0$ and the constants in
these estimates are independent of the center and of $R\geq4K^2$.
This verifies Assumption~3 of Section~\ref{sec_reduction} and
completes the proof of Proposition~\ref{prop_annular}.\qed\par

\appendix
\section{Complex geometric optics solutions and the
\texorpdfstring{$\bd$-equation}{d-bar equation}}\label{sec_dbar}

For completeness and for the convenience of the reader, we recall
the construction of the CGO solutions \cite{Fad,SU} and the
derivation of the $\bd$-equation in the complex frequency
variable \cite{BC,Nachman,HN}.

\begin{proof}[Proof of Proposition~\ref{prop_cgo}]
Let $B_0$ be an open ball containing $\ol\Omega$. We extend
$q$ to a function in $C_c^\infty(B_0)$, still denoted by $q$.
Let $\zeta\in\C^n\setminus\{0\}$ be such that $\zeta^2=0$.
Seeking a solution of $(-\Delta+q)\psi=0$ in $B_0$ of the
form $\psi=e^{x\cdot\zeta}\mu$, we are led to the equation
\[
 e^{-x\cdot\zeta}(-\Delta)(e^{x\cdot\zeta}\mu)
 =(-\Delta-2\zeta\cdot\nabla)\mu=-q\mu\quad\text{in }B_0.
\]

With the convention
\[
 \mathcal Fv(\xi)=\wh v(\xi)
 =\int_{\R^n}e^{-\ii x\cdot\xi}v(x)\dd x,
 \qquad v\in\mathcal S(\R^n),
\]
the symbol of the conjugated Laplacian is given by
$p_\zeta(\xi)=|\xi|^2-2\ii\zeta\cdot\xi=-(\zeta+\ii\xi)^2$.
On the zero set of $p_\zeta$, the vector $\zeta+\ii\xi$ is
null and has real part $\re\zeta\ne0$. Since
$\nabla_\xi p_\zeta=-2\ii(\zeta+\ii\xi)$, the gradients in
$\xi$ of $\re p_\zeta$ and $\im p_\zeta$ are orthogonal and
both have length $2|\re\zeta|$ there. Thus we may use
$s_1=\re p_\zeta$ and $s_2=\im p_\zeta$ as two of the local
coordinates near the zero set, depending smoothly on $\zeta$.
The local integrability of $1/p_\zeta$ follows from that of
$1/(s_1+\ii s_2)$ in $\R^2$. Furthermore, for fixed $\zeta$,
$1/p_\zeta(\xi)=O(|\xi|^{-2})$ as $|\xi|\to\infty$. Thus
\[
 g_\zeta=\mathcal F^{-1}\left(\frac1{p_\zeta}\right)
 \in\mathcal S'(\R^n)
\]
is a tempered fundamental solution of $-\Delta-2\zeta\cdot\nabla$,
called the Faddeev Green function. For $v\in L^2(\R^n)$ of
compact support, let
\begin{equation}\label{multiplier}
 G_\zeta v=g_\zeta*v,\qquad
 \wh{G_\zeta v}(\xi)=\frac{\wh v(\xi)}{p_\zeta(\xi)}.
\end{equation}

Since $(-\Delta-2\zeta\cdot\nabla)G_\zeta v=v$, it suffices
to solve the integral equation
\begin{equation}\label{amplitude_eq}
 \mu=1-G_\zeta(q\mu)\quad\text{in }B_0.
\end{equation}
Here and in what follows, for $v$ defined on $B_0$, we extend
$qv$ by zero outside $B_0$ and restrict $G_\zeta(qv)$ to $B_0$.

We shall solve \eqref{amplitude_eq} in $H^n(B_0)$ by a Neumann
series. Applying the weighted Sobolev estimate of
\cite[Corollary~2.2]{SU} with $m=n$ and $\delta=-1/2$
to $(\Delta+2\zeta\cdot\nabla)G_\zeta(qv)=-qv$, we obtain
\[
 \|G_\zeta(qv)\|_{H^n(B_0)}
 \leq\frac C{|\zeta|}\|v\|_{H^n(B_0)},
 \qquad v\in H^n(B_0),\quad |\re\zeta|\geq1.
\]
Here we used that $q\in C_c^\infty(B_0)$ and that the weights
are bounded above and away from zero on $B_0$. See also the
proof of \cite[Proposition~3.6]{SU} for the Fourier representation
of the solution.

We fix $L\geq1$ so large that $C/L\leq1/2$. Then for
$|\re\zeta|\geq L$, the unique solution of \eqref{amplitude_eq}
in $H^n(B_0)$ is given by
\begin{equation}\label{Neumann}
 \mu(\cdot,\zeta)=(I+G_\zeta q)^{-1}1
 =\sum_{k=0}^\infty(-G_\zeta q)^k1.
\end{equation}
Thus $\psi=e^{x\cdot\zeta}\mu$ solves $(-\Delta+q)\psi=0$
in $B_0$ and by elliptic regularity
$\psi(\cdot,\zeta)\in C^\infty(B_0)$.

It follows from \eqref{Neumann} that
\begin{equation}\label{amplitude_decay}
 \|\mu(\cdot,\zeta)-1\|_{H^n(B_0)}
 \leq\frac C{|\zeta|},\qquad
 |\wh{q\mu(\cdot,\zeta)}(\xi)|
 \leq C(1+|\xi|)^{-n}.
\end{equation}
For the second estimate we used that $q\mu$ has fixed compact
support, so that the $L^1$ norms of its derivatives of order at
most $n$ are bounded by $C\|\mu\|_{H^n(B_0)}\leq C$.
The estimate \eqref{cgo_est} now follows from
\eqref{amplitude_decay} by Sobolev embedding.

\noindent\textit{The $\bd$-equation.}
Let $z\mapsto\zeta(z)$ be as in \textup{(ii)} of
Proposition~\ref{prop_cgo} and write $\zeta=\zeta(z)$.
Let us derive the $\bd$-equation for our choice of the Fourier
transform and complex-valued $q$, cf.\
\cite[(1.20), (1.25), (2.6)--(2.7)]{HN} with spectral parameter
$-\ii\zeta$. The characteristic set of $p_\zeta$ is the sphere
\begin{equation}\label{sphere}
 \Sigma_\zeta=p_\zeta^{-1}(0)
 =\{\xi\in(\re\zeta)^\perp:|\xi+\im\zeta|=|\re\zeta|\}.
\end{equation}

Let us first verify the asserted regularity of $\psi$ with
respect to $\zeta$. We localize the multiplier in
\eqref{multiplier} by a fixed cutoff in $C_c^\infty(\R^n)$
equal to one near $\Sigma_\zeta$ for all nearby values of
$\zeta$. Using a partition of unity and the local coordinates
introduced above, we see that the singular factor in
each integral is the fixed locally integrable function
$1/(s_1+\ii s_2)$. Thus the corresponding kernel on $\ol B_0\times\ol B_0$ depends smoothly on $\zeta$,
together with all its derivatives in the space variables.
The remaining part of the multiplier depends smoothly on
$\zeta$ in $L^\infty(\R^n)$. Since $q\in C_c^\infty(B_0)$,
it follows that $G_\zeta q$ and hence the inverse in
\eqref{Neumann} depend smoothly on $\zeta$ in operator norm
on $H^n(B_0)$. By Sobolev embedding this gives the asserted
regularity of $\psi$ with values in $C(\ol\Omega)$.

In view of \eqref{multiplier}, to compute $\p_{\bar z}G_\zeta$
it suffices to differentiate $1/p_\zeta$ in the sense of
distributions. By the linear independence of the two gradients
above, the map $(z,\xi)\mapsto p_{\zeta(z)}(\xi)$ is a
submersion near its zero set. Since $p_{\zeta(z)}(\xi)$ is
holomorphic in $z$, the identity $\p_{\bar w}(1/w)=\pi\delta_0$
in $\mathcal D'(\C)$ and the chain rule for pullbacks of
distributions, see \cite[(3.1.12), Theorem~6.1.2 and (6.1.2)]{HorI},
give
\[
 \p_{\bar z}\left(\frac1{p_\zeta}\right)
 =\pi\,\ol{\p_z p_\zeta}\,\delta_0(\re p_\zeta,\im p_\zeta).
\]
This identity holds for each $z$, since in the local coordinates
above both sides depend smoothly on $z$ with values in
$\mathcal D'(\R^n_\xi)$.

By the orthogonality of the two gradients, the normal Jacobian
of $\xi\mapsto(\re p_\zeta,\im p_\zeta)$ on $\Sigma_\zeta$ is
$4|\re\zeta|^2=2|\zeta|^2$. Since
$\p_z p_\zeta=-2\ii\zeta'(z)\cdot\xi$, the coarea formula,
see \cite[Exercise~6.1.4 and its solution on p.~407]{HorI}, gives
\[
 \p_{\bar z}\left(\frac1{p_\zeta}\right)
 =\frac{\pi\ii}{|\zeta|^2}\ol{\zeta'(z)\cdot\xi}\,
       \dd S\big|_{\Sigma_\zeta},
\]
where $\dd S$ denotes Euclidean surface measure.

Differentiating \eqref{amplitude_eq} with respect to $\bar z$
and using Fourier inversion, we obtain
\[
 \begin{aligned}
 (I+G_\zeta q)\p_{\bar z}\mu
 &= -\big(\p_{\bar z}(G_\zeta q)\big)\mu\\
 &= -\frac{\pi\ii}{(2\pi)^n|\zeta|^2}
 \int_{\Sigma_\zeta}\ol{\zeta'(z)\cdot\xi}\,
 \wh{q\mu(\cdot,\zeta)}(\xi)e^{\ii x\cdot\xi}\dd S(\xi).
 \end{aligned}
\]
For $\xi\in\Sigma_\zeta$, the frequency $\zeta+\ii\xi$ is
null and has real part $\re\zeta$. Since
$p_\zeta(\tau+\xi)=p_{\zeta+\ii\xi}(\tau)$, a change of
variables in \eqref{multiplier} gives
\[
 G_\zeta(e^{\ii x\cdot\xi}v)
 =e^{\ii x\cdot\xi}G_{\zeta+\ii\xi}v
\]
for $v\in L^2(\R^n)$ of compact support. Applying this identity
with $v=q\mu(\cdot,\zeta+\ii\xi)$ and using
\eqref{amplitude_eq} at the shifted frequency, we get
\[
 (I+G_\zeta q)^{-1}e^{\ii x\cdot\xi}
 =e^{\ii x\cdot\xi}\mu(x,\zeta+\ii\xi).
\]
Since the integrand above is continuous on $\Sigma_\zeta$
with values in $H^n(B_0)$, we may apply the bounded operator
$(I+G_\zeta q)^{-1}$ under the integral. Multiplying by
$e^{x\cdot\zeta}$, which is holomorphic in $z$, we obtain
\begin{equation}\label{dbar}
 \p_{\bar z}\psi(x,\zeta)=-\frac{\pi\ii}{(2\pi)^n|\zeta|^2}
 \int_{\Sigma_\zeta}\ol{\zeta'(z)\cdot\xi}\,
 \wh{q\mu(\cdot,\zeta)}(\xi)\psi(x,\zeta+\ii\xi)\dd S(\xi).
\end{equation}

\noindent\textit{Proof of \eqref{cgo_dbar_est}.}
Since $\Sigma_\zeta$ is an $(n-2)$-dimensional sphere, its area
in a ball of radius $r$ is bounded by $Cr^{n-2}$ independently
of $\zeta$ and of the center of the ball. It follows from
\eqref{amplitude_decay} that
\[
 \int_{\Sigma_\zeta}|\xi|\,|\wh{q\mu(\cdot,\zeta)}(\xi)|\dd S(\xi)
 \leq C.
\]
Indeed, on $2^k\leq|\xi|<2^{k+1}$, $k\geq0$, the integral is
at most $C2^k2^{-kn}2^{k(n-2)}=C2^{-k}$, and the integral over
$|\xi|<1$ is bounded uniformly as well.

Multiplying \eqref{dbar} by $g\in L^1(\Omega)$ and integrating
over $\Omega$, we obtain
\[
 \left|\int_\Omega g(x)\p_{\bar z}\psi(x,\zeta(z))\dd x\right|
 \leq C\frac{|\zeta'(z)|}{|\zeta|^2}
 \max_{\xi\in\Sigma_\zeta}
 \left|\int_\Omega g(x)\psi(x,\zeta+\ii\xi)\dd x\right|.
\]
Finally, as $\xi$ ranges over $\Sigma_\zeta$, the vector
$\zeta+\ii\xi$ ranges over all null frequencies with real part
$\re\zeta$. This proves \eqref{cgo_dbar_est}.
\end{proof}

\subsection*{Acknowledgements}
The research of K.K. is partially supported by the National Science Foundation (DMS 2408793). 

\par\raggedbottom
\bigskip
\noindent\textbf{AI use declaration.}
The formulation of the central Proposition~\ref{prop_annular} and the main ideas of its proof
arose in the course of exploratory discussions with OpenAI's
ChatGPT. We subsequently developed and considerably simplified
the arguments. ChatGPT also assisted in the preparation of the
manuscript. The authors take full
responsibility for the mathematical content of the paper.

\renewcommand{\baselinestretch}{1.0}\selectfont

\end{document}